\documentclass[11pt,reqno]{amsart}
\usepackage{amsmath,amsfonts,amssymb,amscd,amsthm,mathtools,mathrsfs}
\usepackage{graphicx}
\usepackage{lmodern}
\usepackage[a4paper,margin=20mm]{geometry}
\usepackage{enumitem,booktabs,array,tabularx,longtable}
\usepackage{microtype,needspace}
\usepackage{tikz,float}
\usepackage{empheq}
\usetikzlibrary{arrows.meta}
\usepackage{cite}
\usepackage[colorlinks=true,linkcolor=blue,citecolor=blue,urlcolor=blue,bookmarksopen=true,bookmarksnumbered=true]{hyperref}
\setlist[enumerate]{itemsep=3pt,topsep=5pt}
\numberwithin{equation}{section}
\theoremstyle{definition}

\usepackage{subcaption}
\usepackage{caption}

\theoremstyle{plain}
\newtheorem{theorem}{Theorem}[section]
\newtheorem{lemma}{Lemma}[section]
\newtheorem{corollary}{Corollary}[section]
\newtheorem{proposition}{Proposition}[section]
\theoremstyle{definition}
\newtheorem{remark}{Remark}[section]

\allowdisplaybreaks[4]
\begin{document}

\title[Inelastic Boltzmann system and its quasi-elastic limit] {On the inelastic Boltzmann system for a binary mixture and its quasi-elastic limit}

\author[Cui]{ Lijing Cui}
\address[Lijing Cui]{\newline School of Mathematics  \newline Hunan University, Changsha 410082 , P. R. China}
\email{lijing\_cui@qq.com}

\author[Ha]{Seung-Yeal Ha}
\address[Seung-Yeal Ha]{\newline Department of Mathematical Sciences and Research Institute of Mathematics \newline Seoul National University, Seoul 08826, Republic of Korea}
\email{syha@snu.ac.kr}

\author[Xiong]{ Linjie Xiong}
\address[Linjie Xiong]{\newline School of Mathematics  \newline Hunan University, Changsha 410082 , P. R. China}
\email{xlj@hnu.edu.cn}

\thanks{\textbf{Acknowledgment}. The work of {\sc S.-Y. Ha} is partially supported by National Research Foundation(NRF) grant funded by the Korea government(MIST) (RS-2025-00514472) and the research of {\sc Linjie Xiong}
was partially supported by the National Natural Science Foundation of China under Grants 11871203 and 11501187} 

\begin{abstract}	
We study global classical solutions and the quasi-elastic limit for the spatially inhomogeneous inelastic Boltzmann system describing a binary mixture of hard spheres with an impact-velocity-dependent restitution coefficient. Building on the near-vacuum theory of Ha and Noh, we dispense with the additional technical integrability assumption used in their construction of mild solutions and establish global existence, uniqueness, and nonnegativity of classical solutions for nonnegative initial data that are sufficiently small in a Maxwellian-weighted ${\mathcal C}^1$-norm. The key estimate retains the dissipative Gaussian factor in the gain operator and uses the restitution map to control its angular integral. Combining this estimate with first-order bounds for the transport profiles yields a fixed-point argument in Maxwellian-weighted ${\mathcal C}^1$-spaces. Under an additional small-impact assumption on the restitution law, we further consider the scaled family $e_\lambda(r)=e(\lambda r)$ and obtain solution bounds and a smallness threshold independent of $\lambda\in(0,1]$. As $\lambda\to0$, the inelastic solutions converge locally uniformly in time, space, and velocity to the unique solution of the corresponding elastic system in the same near-vacuum class. 
\end{abstract}


\maketitle

\tableofcontents

\section{Introduction}\label{sec:1}
\setcounter{equation}{0}
Inelastic Boltzmann systems describe dilute gases whose particles lose kinetic energy during collisions. Such models are particularly relevant to granular gases, where the dissipative character of an impact is encoded by the restitution coefficient; see~\cite{BrilliantovPoschel2004,Goldhirsch2003}. For a mixture, the evolution involves both collisions within each species and collisions between different species. The resulting coupling must be treated together with the loss of kinetic energy. General background on the Boltzmann equation and collisional kinetic theory can be found in~\cite{Cercignani1988,CercignaniIllnerPulvirenti1994,Glassey1996,Villani2002}. In this paper, we develop a near-vacuum theory of the inelastic Boltzmann system for binary gas mixtures in two directions. Starting from the mild-solution framework of Ha and Noh~\cite{HaNoh2010}, we remove the additional technical integrability assumption used in that work and obtain global classical solutions. We then establish a quasi-elastic limit, with estimates and a smallness threshold that are uniform in the parameter governing the restitution law. To set up the stage, we begin with a brief discussion on the inelastic Boltzmann system. 

Consider a binary mixture with species $A$ and $B$ on the whole space ${\mathbb R}^6 = {\mathbb R}_x^3 \times {\mathbb R}_v^3$, of masses $m_A,m_B>0$, respectively. Then, temporal-phase space dynamics of the one-particle distribution functions $F_A = F_A(t,x,v)$ and $F_B = F_B(t,x,v)$ are governed by the Cauchy problem for the following system of Boltzmann equations:
\begin{equation}
\begin{cases} \label{UUequ}
\displaystyle \partial_tF_A+v\cdot\nabla_xF_A
 =Q^{AA}(F_A,F_A)+Q^{AB}(F_A,F_B), \quad (t, x, v) \in {\mathbb R}_+ \times {\mathbb R}^6, \\
\displaystyle \partial_tF_B+v\cdot\nabla_xF_B
 =Q^{BB}(F_B,F_B)+Q^{BA}(F_B,F_A),\\
\displaystyle (F_A,F_B) \Big|_{t=0} =(F_{A0},F_{B0}).
\end{cases} 
\end{equation}
Here $Q^{\alpha\beta}$ describes hard-sphere collisions between particles of species $\alpha$ and $\beta$ with $\alpha, \beta \in \{A, B \}$. We assume that the restitution coefficient depends on the normal impact speed. The collision rules conserve momentum and the number of particles of each species, while kinetic energy is dissipated. The precise collision law and the assumptions on the restitution coefficient are given in Section~2.

The near-vacuum theory for the elastic Boltzmann equation rests on the interplay between free transport and the quadratic collision operator. The iteration of Kaniel and Shinbrot~\cite{KanielShinbrot1978}, the global existence result of Illner and Shinbrot~\cite{IllnerShinbrot1984}, and the local-Maxwellian framework of Toscani~\cite{Toscani1988} provide important approaches to this problem. For elastic binary mixtures, Ha, Noh, and Yun~\cite{HaNohYun2007} established global existence and stability of mild solutions for small, exponentially decaying data. For inelastic collisions, Alonso~\cite{Alonso2009} treated the spatially inhomogeneous one-species equation near vacuum, while Mischler, Mouhot, and Rodr\'{i}guez Ricard~\cite{MischlerMouhotRicard2006} developed a Cauchy theory in spatially homogeneous setting.

The work most directly related to the present paper is that of Ha and Noh~\cite{HaNoh2010}, who proved global existence and stability of mild solutions for inelastic gas mixtures under smallness and exponential decay assumptions. Their framework also imposes an additional integrability condition, denoted by~(C4) in the aforementioned work. Our first objective is to dispense with this condition in the construction of global solutions. This requires a gain estimate that uses the dissipative structure of the collision law instead of assuming the additional integrability restriction. Once this estimate is available, we establish the first-order regularity for the coupled system and obtain classical, rather than merely mild, solutions for ${\mathcal C}^1$-initial data.

To formulate the estimates, we introduce the transport profiles and collision operator along the particle trajectory (or bi-characteristics):
\[ F_\alpha^\#(t,x,v):=F_\alpha(t,x+tv,v), \quad Q^{\alpha\beta\#}(F_\alpha,F_\beta)(t,x,v):=Q^{\alpha\beta}(F_\alpha,F_\beta)(t,x+tv,v). \]
 Along the trajectory,~system \eqref{UUequ} becomes
\begin{equation*}\label{eq:mild}
F_\alpha^\#(t,x,v)=F_{\alpha0}(x,v)
+\sum_{\beta\in\{A,B\}}\int_0^t
Q^{\alpha\beta\#}(F_\alpha,F_\beta)(s,x,v)\,ds,
\qquad \alpha\in\{A,B\}.
\end{equation*}
Throughout the paper, we work with the Gaussian weights:
\[ M_\alpha(x,v):=\exp[-m_\alpha(p|x|^2+q|v|^2)], \]
where $p,q>0$, and we control the profiles and their first derivatives in $x$ and $v$ by these weights, uniformly for $t\geq0$.

The main gain estimate preserves the Gaussian factor produced by energy dissipation in the inverse collision. A change of the normal impact variable through the restitution map cancels the restitution and Jacobian factors in the angular integral. The remaining integral is bounded by separating the region where the restitution coefficient is bounded away from zero from the region where dissipation provides Gaussian decay. This is the step that avoids condition~(C4) in \cite{HaNoh2010}. Expressing the collision operators in terms of the relative velocity then gives bilinear estimates for the first derivatives of the transport profiles, without differentiating the collision kernel with respect to the base velocity. A contraction argument then yields a unique global classical solution in the weighted class, and a Kaniel--Shinbrot comparison scheme establishes nonnegativity for nonnegative initial data.

Our second objective is to justify the passage from the inelastic mixture to the elastic one (the quasi-elastic limit). The elastic limit for spatially homogeneous inelastic hard spheres was studied by Mischler and Mouhot~\cite{MischlerMouhot2009}. Here we retain spatial dependence and the coupling between the two species. Under the additional restitution assumptions stated in Section~2, we consider $e_\lambda(r):=e(\lambda r)$, $0<\lambda\leq1$, so that $e_\lambda(r)\to1$ as $\lambda\to0$. The gain estimates are uniform in $\lambda$, allowing all solutions to be constructed in the same Maxwellian-weighted ${\mathcal C}^1$-ball. Uniform bounds on the profiles and their first derivatives provide local compactness. A representation of the gain term in pre-collisional impact variables allows passage to the limit without requiring convergence of the inverse Jacobian factors. The limit solves the elastic integral system, and uniqueness in the small Maxwellian-bounded class identifies it and yields convergence of the whole family. The resulting convergence is locally uniform in time, space, and velocity. \newline

The rest of this paper is organized as follows. In Section~2, we introduce the collision mechanism, the functional setting, and the main results. In Section~3, we establish the collision estimates that replace the additional integrability assumption. In Section~4, we prove global existence, uniqueness, and nonnegativity of classical solutions. In  Section~5, we derive estimates uniform in the restitution parameter and prove the quasi-elastic limit. 

 \section{A framework and main results}\label{sec:2}
 \setcounter{equation}{0}
 In this section, we present a sufficient framework for a global existence of classical solutions and quasi-elastic limit in terms of  restitution coefficient, and then discuss our main results.
 \subsection{A sufficient framework}
In this subsection, we describe the main framework employed in this paper. We first discuss an inelastic collision process that conserves the mass and momentum but dissipates the energy. Suppose two particles $\alpha$ and $\beta$ with masses $m_\alpha,m_\beta$ and velocities $v$ and $v_*$ are employed in the collision process, and $\bar{v}$ and $\bar{v_*}$ denote the post-collisional velocities resulting from pre-collisional velocities $v,v_*$ :
\begin{equation}\label{eq:inelastic-collision-law}
    \begin{aligned}
         m_\alpha \bar{v}+m_\beta \bar{v}_*=m_\alpha v+m_\beta v_*,\\
        (\bar{v}-\bar{v}_*)\cdot\omega =-e(v-v_*)\cdot\omega ,\\
    \end{aligned}
\end{equation}
Where $\omega \in \mathbb S^2$ and $e=e(v,v_*,\omega) \in \left [ 0,1 \right ]$ represent the free parameter for the scattering angle and a restitution coefficient, respectively. The inelastic nature of the collision process is encoded in the restitution coefficient $e$. $e=0$ and 1 correspond to the sticky collision and elastic collision respectively. The relation \eqref{eq:inelastic-collision-law} yields 
\begin{equation}\label{post-collision velocity}
    \begin{aligned}
        \bar{v}&=v+\frac{m_\beta}{m_\alpha +m_\beta} (1+e ) (\omega \cdot (v_*-v))\omega ,\\
        \bar{v}_*&=v_*-\frac{m_\alpha }{m_\alpha +m_\beta} (1+e) (\omega \cdot (v_*-v))\omega.
    \end{aligned}
\end{equation}
Note that the relation \eqref{post-collision velocity} leads to the decay of kinetic energy:
\begin{equation}\label{decay of kinetic energy}
m_\alpha\left | \bar{v} \right |^{2}+m_\beta \left | \bar{v}_* \right |^{2} =m_\alpha\left | v \right |^{2}+m_\beta \left | v_* \right |^{2}-\frac{m_\alpha m_\beta}{m_\alpha +m_\beta }(1-e^{2} )[(v-v_*)\cdot \omega ]^{2}.
\end{equation}
In the sequel, we denote by the pair $(v',v_*')$ the pre-collisional velocities resulting in $(v,v_*)$ after the inelastic collision process \eqref{eq:inelastic-collision-law}:
\begin{equation}\label{velocities}
    \begin{aligned}
        v&=v'+\frac{m_\beta}{m_\alpha +m_\beta} (1+e') (\omega \cdot (v_*'-v'))\omega ,\\
        v_*&=v_*'-\frac{m_\alpha }{m_\alpha +m_\beta} (1+e' ) (\omega \cdot (v_*'-v'))\omega.
    \end{aligned}
\end{equation}
Note that $v'$ and $v_*'$ are different from the $\bar{v}$ and $\bar{v_*}$ (for the elastic collision, they are just the same because the collision process is micro-reversible and measure-preserving). \newline

We next return to the functional setting. For this, we introduce a local Maxwellian: 
\begin{align*}
    M_\alpha(x,v)&:=e^{-m_\alpha(p\left | x \right |^2+q\left | v \right | ^2 )},\qquad p,q>0,\ \alpha\in\{A,B\},
\end{align*}
and define a set and norm bounded by the local Maxwellian:
\begin{align*}
\begin{aligned} \label{B-0-0}
\hspace{-0.5cm} &S'_{\alpha}:= \left\{ f\in C\bigl([0,T];L^{1}(\mathbb{R}^{3}_{x}\times\mathbb{R}^{3}_{v})\bigr): \begin{aligned}[t] &\exists\,\delta_{\alpha}>0 \text{ such that } \\
\hspace{-0.5cm}    &|f(t,x,v)|\le \delta_{\alpha} M_{\alpha}(x,v)
    \end{aligned} \right\}, \qquad \text{for some } T>0.\\
\hspace{-0.5cm}    &S_\alpha :=\left \{ f(t,x,v) : f(t,x,v),\nabla_x f(t,x,v),\nabla_v f(t,x,v)\in C(\mathbb{R}\times \mathbb{R}^3\times \mathbb{R}^3)\right \} ,\\
\hspace{-0.5cm}    &S_{\alpha\delta _\alpha} =\left \{ f\in S_\alpha:\left|\!\left|\!\left|f\right|\!\right|\!\right|_\alpha\le\delta _\alpha   \right\}, \quad \|f\|_\alpha :=\sup_{0 \leq t <\infty}\ \sup_{(x,v)\in\mathbb{R}^3\times\mathbb{R}^3}e^{m_\alpha(p|x|^2+q|v|^2)}\,|f(t,x,v)|,\\
\hspace{-0.5cm} &\left|\!\left|\!\left|f(t,x,v)\right|\!\right|\!\right|_\alpha :=\|f\|_\alpha+\|\nabla_x f\|_\alpha+\|\nabla_v f\|_\alpha.
\end{aligned}
\end{align*}

\vspace{0.5cm}

Throughout the paper, the restitution coefficient $e:[0,\infty)\to(0,1]$ satisfies the following set of assumptions  $({\mathcal F}_A)$:
\begin{itemize}
\item $({\mathcal F}_A1)$:~ $e$ is absolutely continuous and depends only on the impact velocity.
\vspace{0.1cm}
\item $({\mathcal F}_A2$):~the map $r~\mapsto~ \Psi(r):=r e(r)$ is strictly increasing and $\Psi([0,\infty))=[0,\infty)$.
\vspace{0.1cm}
\item $({\mathcal F}_A3$):~$e$ is non-increasing, and there exist constants $a>0$ and $\gamma>0$ such that
\[
e(r)\sim 1-a r^\gamma
\qquad \text{as } r\to0.
\]
\end{itemize}
For $0<\lambda\le 1$, we define the scaled restitution coefficient
\[
e_\lambda(r):=e(\lambda r),
\]
\begin{remark}\label{rem:restitution}
Note that the assumptions ${({\mathcal F}_A1)}-{({\mathcal F}_A3)}$ yield several structural properties that will be used repeatedly in the sequel.
\begin{enumerate}
\item[(i)] Since
\[
\psi:[0,\infty)\to[0,\infty),\qquad \psi(r):=r e(r),
\]
is strictly increasing and onto by $({\mathcal F}_A2)$, it is a bijection from $[0,\infty)$ onto $[0,\infty)$. Therefore, its inverse $\vartheta:=\psi^{-1}:[0,\infty)\to[0,\infty)$ is well defined.
\vspace{0.1cm}

\item[(ii)] The condition $({\mathcal F}_A1)$ guarantees
\begin{align*}
   J=\left | \frac{\partial (\bar{v},\bar{v}_*)}{\partial (v,v_*)}  \right |=e(\left | (v-v_*)\cdot\omega  \right | ) + \left | (v-v_*)\cdot\omega  \right |  \dot{e} (\left | (v-v_*)\cdot\omega  \right | ).
\end{align*}
\vspace{0.1cm}
\item[(iii)] For each $\lambda\in(0,1]$, we define the scaled restitution coefficient $e_\lambda(r):=e(\lambda r)$. Then the associated map
\[
\psi_\lambda(r):=r e_\lambda(r)=r e(\lambda r)=\frac1\lambda \psi(\lambda r)
\]
is again a bijection from $[0,\infty)$ onto $[0,\infty)$. Its inverse is given by
\[
\vartheta_\lambda(s)=\frac1\lambda \vartheta(\lambda s), \quad 
J_\lambda(r):=\psi_\lambda'(r)=e_\lambda(r)+r \dot{e} _\lambda(r),
\quad\text{for a.e. }r>0.
\]
\vspace{0.1cm}
\item[(iv)] By $({\mathcal A}_3)$, the restitution coefficient is quasi-elastic near the origin. In particular,
\[
e(r)\to 1,\qquad\text{as }r\to 0.
\]
Therefore, for every fixed $r\ge 0$, we have
\[
e_\lambda(r)=e(\lambda r)\to 1,
\qquad\text{as }\lambda\to 0,
\]
\item[(v)] The physically relevant viscoelastic hard-sphere restitution coefficient satisfies all the assumptions $({\mathcal F}_A1)-({\mathcal F}_A3)$.
\end{enumerate}
\end{remark}
\subsection{Main results}
In this subsection, we briefly summarize the main results that will follow after this section. Assume that the restitution coefficient $e:[0,\infty)\to(0,1]$ satisfies $({\mathcal F}_A1)$-$({\mathcal F}_A2)$. Our first main result establishes the global well-posedness of the inelastic Boltzmann system \eqref{UUequ}. The first two results are concerned with the global existence of nonnegative classical solution to the Cauchy problem \eqref{UUequ}.
\begin{theorem}\label{thm:existence}
Suppose that the restitution coefficient \(e=e(|(v-v_\ast)\cdot \omega|)\) satisfies $({\mathcal F}_A1)$-$({\mathcal F}_A2)$. There exist constants $\delta_A>0$ and $\delta_B>0$ such that, if $\delta_A$ and $\delta_B$ are sufficiently small and the initial data satisfy 
\begin{equation*} \label{B-0}
F_{A0},F_{B0}\in {\mathcal C}^1(\mathbb{R}^3_x\times\mathbb{R}^3_v), \quad \left|\!\left|\!\left|F_{A0}\right|\!\right|\!\right|_A \le \frac{\delta_A}{2},
    \quad \left|\!\left|\!\left|F_{B0}\right|\!\right|\!\right|_B \le \frac{\delta_B}{2}. 
\end{equation*}
    Then the Boltzmann system~\eqref{UUequ} with restitution coefficient \(e=e(|(v-v_\ast)\cdot \omega|)\), admits a unique classical solution $(F_A,F_B)$ such that $ \left|\!\left|\!\left|F_\alpha^\#\right|\!\right|\!\right|_\alpha \le \delta_\alpha,$ for every $\alpha\in\{A,B\}$,
\end{theorem}
\begin{proof}
The proof requires several estimates and is given in Section~\ref{sec:4.1.2}.
\end{proof}

\begin{theorem}[Positivity of classical solutions]\label{thm:positivity}
Suppose that the assumptions of Theorem~\ref{thm:existence} hold, and let $(F_A,F_B)$ be the unique global classical solution
to the Boltzmann system~\eqref{UUequ} constructed in Theorem~\ref{thm:existence}. Assume further that
\[
F_{A0}(x,v)\ge 0,
\quad
F_{B0}(x,v)\ge 0,
\quad \forall~(x,v)\in \mathbb{R}^3\times\mathbb{R}^3.
\]
Then, we have
\begin{equation} \label{B-1}
F_A(t,x,v)\ge 0,
\quad
F_B(t,x,v)\ge 0
\quad
\text{for all } t\ge 0,\ (x,v)\in \mathbb{R}^3\times\mathbb{R}^3.
\end{equation}
\end{theorem}
\begin{proof} Since the proof needs several technical estimates, we postpone its proof in Section \ref{sec:4.2.2}.
\end{proof}
\begin{remark}
Note that along characteristics, the relations \eqref{B-1} are equivalent to 
\[
F_A^\#(t,x,v)\ge 0,
\qquad
F_B^\#(t,x,v)\ge 0
\qquad
\text{for all } t\ge 0,\ (x,v)\in \mathbb{R}^3\times\mathbb{R}^3.
\]
Moreover, for each $\alpha\in\{A,B\}$, the solution satisfies $\|F_\alpha^\#\|_\alpha \le \delta_\alpha.$
\end{remark}

\vspace{0.5cm}

Next we return to the last main result on quasi-elastic limit. Suppose that the restitution coefficient $e:[0,\infty)\to(0,1]$ satisfies  $({\mathcal F}_A1)$-$({\mathcal F}_A3)$. Our second principal result addresses the quasi-elastic limit associated with the
scaled restitution family:
\[
e_\lambda(r):=e(\lambda r), \qquad 0<\lambda\le 1.
\]
By Remark~\ref{rem:restitution}, each $e_\lambda$ satisfies the same structural assumptions as the
original restitution law, and for every fixed $r\ge 0$ one has
\[
e_\lambda(r)\to 1 \qquad \text{as } \lambda\to 0.
\]
For each $0<\lambda\le1$, the system exhibits energy dissipation. In this case, $(F_A^{\#,\lambda},F_B^{\#,\lambda})$ satisfy the Boltzmann system with an inelastic collision operator:
\begin{equation}\label{inelastic integral equation}
\hspace{-0.5cm}    \begin{cases}
      \displaystyle   F_A^{\#,\lambda}(t,x,v)
        =F_{A0}(x,v)+\int_0^t
        \Bigl[
        Q^{AA\#,\lambda}(F_A^\lambda,F_A^\lambda)
        +
        Q^{AB\#,\lambda}(F_A^\lambda,F_B^\lambda)
        \Bigr](s,x,v)\,ds, \\
       \displaystyle F_B^{\#,\lambda}(t,x,v)
        =F_{B0}(x,v)+\int_0^t
        \Bigl[
        Q^{BB\#,\lambda}(F_B^\lambda,F_B^\lambda)
        +
        Q^{BA\#,\lambda}(F_B^\lambda,F_A^\lambda)
        \Bigr](s,x,v)\,ds .
    \end{cases}
\end{equation}
When the restitution coefficient $e(r)\equiv1$, the system conserves energy. In this case, $F_A^{\#,(1)}$ and $F_B^{\#,(1)}$ satisfy the Boltzmann system with an elastic collision operator:
\begin{equation}\label{elastic integral equation}
    \begin{cases}
    \displaystyle   F_A^{\#,(1)}(t,x,v) =F_{A0}(x,v)+\int_{0}^{t} [Q^{AA\#,(1)}(F_A^{(1)},F_A^{(1)})+Q^{AB\#,(1)}(F_A^{(1)},F_B^{(1)})]ds, \\
    \displaystyle   F_B^{\#,(1)}(t,x,v) =F_{B0}(x,v)+\int_{0}^{t} [Q^{BB\#,(1)}(F_B^{(1)},F_B^{(1)})+Q^{BA\#,(1)}(F_B^{(1)},F_A^{(1)})] ds.
    \end{cases}
\end{equation}
\vspace{0.2cm}
Now, we introduce 
Before we present our last main result, we introduce a set of conditions on the initial data:
\begin{itemize}
\item
$({\mathcal F}_B1)$:~The initial data are continuously differentiable and nonnegative:
\[
F_{A0},F_{B0}\in {\mathcal C}^1(\mathbb{R}^6_{x,v}),\quad
F_{A0}\ge 0,\quad F_{B0}\ge 0.
\]
\item
$({\mathcal F}_B2)$:~The initial data are sufficiently small in the sense that 
\[
|||F_{A0}|||_A\le \frac{\delta_A}{2},\quad
|||F_{B0}|||_B\le \frac{\delta_B}{2},
\]
where $\delta_A$ and $\delta_B>0$ are chosen so that the conclusions of Theorem~\ref{thm:existence} hold simultaneously for every scaled law $e_\lambda$ ($0<\lambda\le 1$). 
\vspace{0.2cm}
\item
$({\mathcal F}_B3)$:~The elastic law satisfies $e\equiv 1.$
\end{itemize}

\begin{theorem}[Quasi-elastic limit]\label{thm:elastic-limit}
Suppose that the assumptions $({\mathcal F}_{B1})$--$({\mathcal F}_{B3})$
hold. For each $\lambda\in(0,1]$, let
\[
(F_A^{\#,\lambda},F_B^{\#,\lambda})
\in S_{A\delta_A}\times S_{B\delta_B}
\]
be the unique nonnegative solution to the inelastic integral
system \eqref{inelastic integral equation}, and let
$(F_A^{\#,(1)},F_B^{\#,(1)})$ be the corresponding unique
nonnegative solution to the elastic integral system
\eqref{elastic integral equation} with the same initial data.
Then, for any $T,R>0$, we have
\begin{equation}\label{B-2}
\lim_{\lambda\to0^+}
\sup_{\substack{0\le t\le T\\ |x|,\,|v|\le R}}
\sum_{\alpha\in\{A,B\}}
\left|
F_\alpha^{\#,\lambda}(t,x,v)
-F_\alpha^{\#,(1)}(t,x,v)
\right|=0.
\end{equation}
\end{theorem}
\begin{proof} We leave its proof in Section \ref{sec:5.2}.
\end{proof}
\begin{remark}
Note that the relation \eqref{B-2} is equivalent to that for every compact set
\[
K\subset [0,\infty)\times \mathbb{R}^6,
\]
we have
\[
\lim_{\lambda \to 0} \sup_{(t,x,v)\in K}
\Bigl(
|F_A^{\#,\lambda}(t,x,v)-F_A^{\#,(1)}(t,x,v)|
+
|F_B^{\#,\lambda}(t,x,v)-F_B^{\#,(1)}(t,x,v)|
\Bigr) = 0.
\]
\end{remark}

\section{Estimates for the Mild Form} \label{sec:Est}
\setcounter{equation}{0}
In this section, we study basic properties of the collision operators and present some basic estimates for the global existence of mild solutions. For this, we introduce the explicit form of collision operators between two species $\alpha$ and $\beta$:  
\begin{equation}
    \begin{aligned}\label{Boltz.Ope.}
        Q^{\alpha \beta }(F_\alpha ,F_\beta )(t,x,v)&=Q_+^{\alpha \beta }(F_\alpha ,F_\beta )(t,x,v)-Q_-^{\alpha \beta }(F_\alpha ,F_\beta )(t,x,v),\\
        Q_+^{\alpha \beta }(F_\alpha ,F_\beta )(t,x,v)&=\int_{\mathbb{R}^3\times\mathbb{S}^2}\frac{\left | \omega \cdot (v-v_*)\right |}{e'J'}F_\alpha (v')F_\beta (v_*')d\omega dv_*,\\
        Q_-^{\alpha \beta }(F_\alpha ,F_\beta )(t,x,v)&=\int_{\mathbb{R}^3\times\mathbb{S}^2}\left | \omega \cdot (v-v_*)\right |F_\alpha (v)F_\beta (v_*)d\omega dv_*,\\
        &=F_\alpha (v) \underbrace{ \int_{\mathbb{R}^3\times\mathbb{S}^2}\left | \omega \cdot (v-v_*)\right |F_\beta (v_*)d\omega dv_*}_{=: R^{\alpha \beta }\left ( F_\beta \right ) (t,x,v)}.
\end{aligned}
\end{equation}
Here $( v',v_*')$ are the pre-collision velocities resulting in $( v,v_*)$ (see the relation \eqref{velocities}), $Q_+^{\alpha \beta }(F_\alpha ,F_\beta )$ and $Q_-^{\alpha \beta }(F_\alpha ,F_\beta )$ are known as the gain and loss operator, respectively, and we use the abbreviated handy notation:
\[  F_\alpha(v)=F_\alpha(t,x,v). \]
In an inelastic collision process, particles are commonly modeled as hard spheres. This is why the kernel $\left | \omega \cdot (v-v_*)\right |$ is used for the collision operator.
\begin{lemma}\label{lem:collision-identity}
    Let $F_\alpha$ and $F_\beta$ be measurable functions decaying at infinity in phase space. Then for any measurable function $\psi(v)$, we have
    \begin{align*}
        (i)\int_{\mathbb{R}^3}&\psi(v)Q^{\alpha\beta}(F_\alpha,F_\beta)(v)dv\\
        &=\int_{\mathbb{R}^6\times\mathbb{S}^2}\left | \omega \cdot (v-v_*)\right |F_\alpha (v)F_\beta (v_*)[\psi (\bar{v})-\psi(v)] d\omega dv_*dv. \\
        (ii)\int_{\mathbb{R}^3}&\psi(v)Q^{\alpha\alpha}(F_\alpha,F_\alpha)(v)dv\\
        &=\frac{1}{2}\int_{\mathbb{R}^6\times\mathbb{S}^2}\left | \omega \cdot (v-v_*)\right |F_\alpha (v)F_\alpha (v_*)[\psi (\bar{v})+\psi (\bar{v}_*)-\psi(v)-\psi (v_*)] d\omega dv_*dv.
    \end{align*}
\end{lemma}
\begin{proof}
\noindent (i)~We use $(v-v_*)\cdot \omega =-e'(v'-v_*')\cdot \omega $ and the change of variables $(v,v_*)\longrightarrow (v',v_*')$ to see
\begin{align*}
	\int_{\mathbb{R}^3}&\psi(v)Q_+^{\alpha\beta}(F_\alpha,F_\beta)(v)dv\\
    &=\int_{\mathbb{R}^6\times\mathbb{S}^2}\frac{\left | \omega \cdot (v-v_*)\right |}{e'J'} F_\alpha (v')F_\beta (v'_*)\psi(v) d\omega dv_*dv\\
    &=\int_{\mathbb{R}^6\times\mathbb{S}^2}\left | \omega \cdot (v-v_*)\right |F_\alpha (v)F_\beta (v_*)\psi (\bar{v}) d\omega dv_*dv,
\end{align*}
where $\bar{v}$ represents the post-collisional velocity for $v$. \newline

\noindent (ii)~Again, we use $\left |(v-v_*)\cdot \omega  \right | =\left |(v_*-v)\cdot \omega  \right |$ and the change of variables $(v,v_*)\longrightarrow (v_*,v)$ to get
\begin{align*}
	\int_{\mathbb{R}^3}&\psi(v)Q^{\alpha\alpha}(F_\alpha,F_\alpha)(v)dv\\
    &=\int_{\mathbb{R}^6\times\mathbb{S}^2}\left | \omega \cdot (v-v_*)\right | [\frac{F_\alpha (v')F_\alpha (v'_*)}{e'J'}-F_\alpha(v)F_\alpha(v_*)] \psi(v) d\omega dvdv_*\\
    &=\int_{\mathbb{R}^6\times\mathbb{S}^2}\left | \omega \cdot (v-v_*)\right | [\frac{F_\alpha (v')F_\alpha (v'_*)}{e'J'}-F_\alpha(v)F_\alpha(v_*)] \psi(v_*) d\omega dvdv_*.
\end{align*}
We add two equalities and apply $(i)$ to get the desired estimate. 
\end{proof}
Now, we are ready to show that the collision operators satisfy the following collisional invariant properties.
\begin{proposition}\label{prop:conservation-laws}
    Let $F_\alpha$ and $F_\beta$ be measurable functions which decay sufficiently fast at infinity in phase space. Then the following estimates hold.
    \begin{align*}
    \begin{aligned}
        & (i)~\int_{\mathbb{R}^3}Q^{\alpha\alpha}(F_\alpha,F_\alpha)(v)dv=\int_{\mathbb{R}^3}Q^{\alpha\beta}(F_\alpha,F_\beta)(v)dv=0\\
        & (ii)~\int_{\mathbb{R}^3}vQ^{\alpha\alpha}(F_\alpha,F_\alpha)(v)dv=0, \quad \int_{\mathbb{R}^3}m_\alpha vQ^{\alpha\beta}(F_\alpha,F_\beta)(v)dv+\int_{\mathbb{R}^3}m_\beta v Q^{\beta\alpha}(F_\beta,F_\alpha)(v)dv=0\\
        & (iii)~\int_{\mathbb{R}^3}m_\alpha \left | v \right |^{2} Q^{\alpha\beta}(F_\alpha,F_\beta)(v)dv+\int_{\mathbb{R}^3}m_\beta \left | v \right |^{2} Q^{\beta\alpha}(F_\beta,F_\alpha)(v)dv\le 0
   \end{aligned}
    \end{align*}
\end{proposition}
\begin{proof}
    The proofs are the direct consequence of Lemma~\ref{lem:collision-identity} and \eqref{decay of kinetic energy}.
\end{proof}
To facilitate the subsequent estimates of the collision operators,
particularly those involving velocity derivatives, it is convenient
to use the relative velocity as an independent integration variable. We set $u=v-v_*$. Then, it follows from \eqref{eq:inelastic-collision-law} and Remark~\ref{rem:restitution} that 
\begin{align*}
    \begin{aligned}
        v'&=v-\frac{m_\beta}{m_\alpha +m_\beta} (1+\frac{1}{e'} ) (\omega \cdot (v-v_*))\omega =v-\frac{m_\beta}{m_\alpha +m_\beta} (1+\frac{1}{e'} ) (\omega \cdot u)\omega, \\
        v_*'&=v_*+\frac{m_\alpha }{m_\alpha +m_\beta} (1+\frac{1}{e'} ) (\omega \cdot (v-v_*))\omega =v-u+\frac{m_\alpha }{m_\alpha +m_\beta} (1+\frac{1}{e'} ) (\omega \cdot u)\omega,
    \end{aligned}
\end{align*}
where  we used the relation:
\[ e'=e(\left | (v'-v_*') \cdot \omega \right | )=e(\vartheta (\left | (v-v_*) \cdot \omega \right | )). \]
Now the collision kernel takes the form of
\begin{equation*}
    Q^{\alpha \beta }(F_\alpha ,F_\beta )(v)=\int_{\mathbb{R}^3\times\mathbb{S}^2}\left | \omega \cdot u\right |\left \{ \frac{F_\alpha (v')F_\beta (v_*')}{e'J'} -F_\alpha (v)F_\beta(v-u)  \right \} d\omega du.
\end{equation*}
We now present three basic estimates. For this, we set 
\[
\rho:=\vartheta(|u\cdot\omega|), \quad
\mu_{\alpha\beta}:=\frac{m_\alpha m_\beta}{m_\alpha+m_\beta}.
\]

\begin{lemma}\label{lem:maxwellian-estimate-variable}
For $\alpha ,\beta \in  \{ A,B \}$ and $t\ge0$, we have
\begin{align*}
\begin{aligned}
& \int_0^t
M_\alpha\bigl(x+\tau(v-v'),v'\bigr)
M_\beta\bigl(x+\tau(v-v_*'),v_*'\bigr)\,d\tau \\
& \hspace{1cm} \le
\left(\frac{\pi}{m_\beta p}\right)^{\frac12}
\frac{1}{|v-v_*|}
\,M_\alpha(x,v)\,
e^{-q m_\beta |v_*|^2}
\exp\!\Big(
-q\mu_{\alpha\beta}\bigl(1-e(\rho)^2\bigr)\rho^2
\Big).
\end{aligned}
\end{align*}
\end{lemma}
\begin{proof} By direct calculations, we have
\begin{align*}
	m_\alpha & \left | x+\tau(v-v') \right | ^{2} +m_\beta  \left | x+\tau(v-v_*') \right | ^{2} \\
     &=(m_\alpha+m_\beta)\left | x+\tau v \right | ^{2}-2\tau(x+\tau v)\cdot (m_\alpha v'+m_\beta  v_*')+\tau^{2}(m_\alpha \left | v' \right | ^{2}+m_\beta  \left | v_*' \right | ^{2}) \\
     &=(m_\alpha+m_\beta)\left | x+\tau v \right | ^{2}-2\tau(x+\tau v)\cdot (m_\alpha v+m_\beta  v_*)+\tau^{2}(m_\alpha \left | v \right | ^{2}+m_\beta  \left | v_* \right | ^{2})\\ 
     &\quad + \tau^{2}\frac{m_\alpha m_\beta }{m_\alpha +m_\beta } (1-e'^{2} )[(v_*'-v')\cdot \omega ]^{2}  \\
     &=m_\alpha  \left | x \right | ^{2} +m_\beta  \left | x+\tau(v-v_*) \right | ^{2}+\tau^{2}\frac{m_\alpha m_\beta }{m_\alpha +m_\beta } (1-e'^{2} )[(v_*'-v')\cdot \omega ]^{2}.
\end{align*}
Therefore, we have
\begin{align}
\begin{aligned} \label{C-1}
&\int_0^t
M_\alpha\bigl(x+\tau(v-v'),v'\bigr)
M_\beta\bigl(x+\tau(v-v_*'),v_*'\bigr)\,d\tau \\
&\hspace{1cm} \le
M_\alpha(x,v)\,e^{-q m_\beta |v_*|^2}
e^{-q\mu_{\alpha\beta}(1-e(\rho)^2)\rho^2}
\int_0^\infty e^{-m_\beta p|x+\tau(v-v_*)|^2}\,d\tau.
\end{aligned}
\end{align}
On the other hand, the standard Gaussian estimate yields
\begin{equation} \label{C-2}
\int_0^\infty e^{-m_\beta p|x+\tau(v-v_*)|^2}\,d\tau
\le
\left(\frac{\pi}{m_\beta p}\right)^{\frac12}
\frac{1}{|v-v_*|}.
\end{equation}
Finally, we substitute \eqref{C-2} into \eqref{C-1} to obtain the desired estimate:
\begin{align*}
&\int_0^t
M_\alpha\bigl(x+\tau(v-v'),v'\bigr)
M_\beta\bigl(x+\tau(v-v_*'),v_*'\bigr)\,d\tau \\
&\qquad\le
\left(\frac{\pi}{m_\beta p}\right)^{\frac12}
\frac{1}{|v-v_*|}
\,M_\alpha(x,v)\,
e^{-q m_\beta |v_*|^2}
e^{-q\mu_{\alpha\beta}(1-e(\rho)^2)\rho^2}.
\end{align*}
\end{proof}
For $\alpha,\beta\in\{A,B\}$ and $r>0,$ we define
\[
B_{\alpha\beta}(r):=
\int_{S^2}
\frac{|u\cdot\omega|}{|u|}
\frac{1}{e(\vartheta(|u\cdot\omega|))\,J(\vartheta(|u\cdot\omega|))}
\exp\!\Big(
-q\mu_{\alpha\beta}\bigl(1-e(\vartheta(|u\cdot\omega|))^2\bigr)\vartheta(|u\cdot\omega|)^2
\Big)\,d\omega,
\]
where $|u|=r$. 
\begin{lemma}\label{lem:Bab-bound}
The following estimate holds.
\[
\sup_{0 \leq r < \infty} B_{\alpha\beta}(r)<\infty.
\]
\end{lemma}
\begin{proof}
Since the integrand depends only on $r=|u|$ and
$|u\cdot\omega|=r|\cos\theta|$, we have
\[
B_{\alpha\beta}(r)
=
4\pi\int_0^{\pi/2}
\frac{\cos\theta\sin\theta}
{e(\vartheta(r\cos\theta))\,J(\vartheta(r\cos\theta))}
\exp\!\Big(
-q\mu_{\alpha\beta}
\bigl(1-e(\vartheta(r\cos\theta))^2\bigr)
\vartheta(r\cos\theta)^2
\Big)\,d\theta.
\]
Making the change of variables
\[
s=r\cos\theta,\qquad ds=-r\sin\theta\,d\theta,
\]
we obtain
\[
\cos\theta\sin\theta\,d\theta
=
-\frac{s}{r^2}\,ds.
\]
Consequently,
\[
B_{\alpha\beta}(r)
=
\frac{4\pi}{r^2}
\int_0^r
\frac{s}{e(\vartheta(s))\,J(\vartheta(s))}
\exp\!\Big(
-q\mu_{\alpha\beta}
\bigl(1-e(\vartheta(s))^2\bigr)
\vartheta(s)^2
\Big)\,ds.
\]
Using the further change of variables
\[
s=\Psi(\rho)=\rho e(\rho),
\qquad ds=J(\rho)\,d\rho,
\]
we see that
\[
\frac{s}{e(\rho)J(\rho)}\,ds
=
\frac{\rho e(\rho)}{e(\rho)J(\rho)}
J(\rho)\,d\rho
=
\rho\,d\rho.
\]
Thus, $B_{\alpha\beta}(r)$ can be rewritten as
\[
B_{\alpha\beta}(r)
=
\frac{4\pi}{r^2}
\int_0^{\vartheta(r)}
\rho\,
\exp\!\Big(
-q\mu_{\alpha\beta}
\bigl(1-e(\rho)^2\bigr)\rho^2
\Big)\,d\rho.
\]

We next establish a uniform bound for $B_{\alpha\beta}(r)$
by exploiting the continuity of the restitution coefficient
near the origin and the dissipative Gaussian factor.

Fix any $0<\eta<e(0)$. By the continuity of $e$ at the origin,
there exists $r_0>0$ such that
\[
e(\rho)\ge \eta,\qquad 0\le \rho\le r_0.
\]
We distinguish the following two cases. \medskip

\noindent $\bullet$~Case 1 ($0<r\le \Psi(r_0)$):~By the monotonicity of $\Psi$, we have
$\vartheta(r)\le r_0$. Hence, for every
$\rho\in[0,\vartheta(r)]$, we have
\[
e(\rho)\ge \eta
\qquad\text{and}\qquad
\rho e(\rho)=\Psi(\rho)\le r.
\]
These two inequalities yield
\[
\rho\le \frac{r}{\eta}.
\]
Therefore, by dropping the exponential factor, we obtain
\[
B_{\alpha\beta}(r)
\le
\frac{4\pi}{r^2}\int_0^{r/\eta}\rho\,d\rho
=
\frac{2\pi}{\eta^2}.
\]
\noindent $\bullet$ Case 2 ($r>\Psi(r_0))$:~In this case, we decompose the interval
$[0,\vartheta(r)]$ into two subsets:
\[
E_1:=\{\rho\in[0,\vartheta(r)]:e(\rho)\ge \eta\},
\qquad
E_2:=\{\rho\in[0,\vartheta(r)]:e(\rho)<\eta\}.
\]

For $\rho\in E_1$, the inequalities
$e(\rho)\ge\eta$ and $\rho e(\rho)\le r$
give $\rho\le r/\eta$. Thus, the contribution from $E_1$
is bounded by
\[
\frac{4\pi}{r^2}\int_{E_1}\rho\,d\rho
\le
\frac{4\pi}{r^2}\int_0^{r/\eta}\rho\,d\rho
=
\frac{2\pi}{\eta^2}.
\]

For $\rho\in E_2$, we have
\[
1-e(\rho)^2\ge 1-\eta^2>0.
\]
Since $r>\Psi(r_0)$, the contribution from $E_2$ satisfies
\begin{align*}
&\frac{4\pi}{r^2}
\int_{E_2}
\rho\,
\exp\!\Big(
-q\mu_{\alpha\beta}
\bigl(1-e(\rho)^2\bigr)\rho^2
\Big)\,d\rho\\
&\qquad\le
\frac{4\pi}{\Psi(r_0)^2}
\int_0^\infty
\rho\,e^{-q\mu_{\alpha\beta}(1-\eta^2)\rho^2}\,d\rho =
\frac{2\pi}
{q\mu_{\alpha\beta}(1-\eta^2)\Psi(r_0)^2}
<\infty.
\end{align*}

Combining the estimates obtained in both cases, we conclude that
\[
\sup_{r>0}B_{\alpha\beta}(r)
\le
\frac{2\pi}{\eta^2}
+
\frac{2\pi}
{q\mu_{\alpha\beta}(1-\eta^2)\Psi(r_0)^2}
<\infty.
\]
This completes the proof.
\end{proof}
\begin{lemma}\label{bounds on the collision operator}
Suppose that $(f,g)\in S_\alpha \times S_\beta$. Then there exists a constant
$C_{\alpha\beta}>0$, depending only on
$m_\alpha,m_\beta,p,q$ and $\|B_{\alpha\beta}\|_{L^\infty(0,\infty)}$, such that
\begin{equation*} \label{C-3}
\left\|
\int_0^t Q^{\alpha\beta\#}_+(f,g)(\tau)\,d\tau
\right\|_\alpha
\le
C_{\alpha\beta}\,\|f\|_\alpha\|g\|_\beta.
\end{equation*}
\end{lemma}
\begin{proof}
We set $\rho=\vartheta(|u\cdot\omega|)$.
Using the representation of the gain operator along characteristics
and the definitions of $\|\cdot\|_\alpha$ and $\|\cdot\|_\beta$,
we obtain
\begin{align*}
&\int_0^t
\bigl|Q^{\alpha\beta\#}_+(f,g)(\tau,x,v)\bigr|\,d\tau\\
&\quad\le
\|f\|_\alpha\|g\|_\beta
\int_{\mathbb R^3\times S^2}
\frac{|u\cdot\omega|}{e(\rho)J(\rho)}
\bigg(
\int_0^t
M_\alpha\bigl(x+\tau(v-v'),v'\bigr) M_\beta\bigl(x+\tau(v-v_*'),v_*'\bigr)\,d\tau
\bigg)\,d\omega\,dv_*.
\end{align*}

Applying Lemma~\ref{lem:maxwellian-estimate-variable}
and recalling the definition of $B_{\alpha\beta}$, we find
\begin{align*}
&\int_0^t
\bigl|Q^{\alpha\beta\#}_+(f,g)(\tau,x,v)\bigr|\,d\tau\\
&\quad\le
\left(\frac{\pi}{m_\beta p}\right)^{1/2}
\|f\|_\alpha\|g\|_\beta M_\alpha(x,v) \int_{\mathbb R^3}
e^{-q m_\beta |v_*|^2}
B_{\alpha\beta}(|v-v_*|)\,dv_*.
\end{align*}

By Lemma~\ref{lem:Bab-bound}, the remaining integral
is uniformly bounded with respect to $v$:
\[
\int_{\mathbb R^3}
e^{-q m_\beta |v_*|^2}
B_{\alpha\beta}(|v-v_*|)\,dv_* \le
\|B_{\alpha\beta}\|_{L^\infty(0,\infty)}
\int_{\mathbb R^3}e^{-q m_\beta |v_*|^2}\,dv_* 
\left(\frac{\pi}{m_\beta q}\right)^{3/2}
\|B_{\alpha\beta}\|_{L^\infty(0,\infty)}.
\]

Consequently,
\begin{equation}\label{C-4}
\int_0^t
\bigl|Q^{\alpha\beta\#}_+(f,g)(\tau,x,v)\bigr|\,d\tau
\le
C_{\alpha\beta}\|f\|_\alpha\|g\|_\beta M_\alpha(x,v),
\end{equation}
where
\[
C_{\alpha\beta}
:=
\left(\frac{\pi}{m_\beta p}\right)^{1/2}
\left(\frac{\pi}{m_\beta q}\right)^{3/2}
\|B_{\alpha\beta}\|_{L^\infty(0,\infty)}.
\]
Dividing \eqref{C-4} by $M_\alpha(x,v)$ and taking
the supremum over $t\ge0$ and $(x,v)\in\mathbb R^6$,
we obtain the desired estimate.
\end{proof}
\section{Inelastic Boltzmann system} \label{sec:Global}
\setcounter{equation}{0}
In this section, we provide the proofs for Theorem \ref{thm:existence} and Theorem \ref{thm:positivity} on the existence of a global nonnegative classical solution to the inelastic Boltzmann system. 
\subsection{Global existence of classical solutions}
In this subsection, we study several a priori estimates to be used in the global existence of classical solutions. 

\subsubsection{Preparatory estimates} \label{sec:4.1.1}
Define 
\begin{align}
\begin{aligned} \label{D-0}
T(F_A^{\#},F_B^{\#}) &= \Big (F_{A0}(x,v)+\int_{0}^{t} Q^{AA\#}(F_A,F_A)+Q^{AB\#}(F_A,F_B) ds,  \\
& \quad F_{B0}(x,v)+\int_{0}^{t} Q^{BB\#}(F_B,F_B)+Q^{BA\#}(F_B,F_A) ds \Big) \\
& =: \bigl(T_A(F_A^\#,F_B^\#),\,T_B(F_A^\#,F_B^\#)\bigr),
\end{aligned}
\end{align}
where $Q^{\alpha\beta\#}(F_\alpha,F_\beta)$ is defined in \eqref{Boltz.Ope.}, and for \(\alpha\in\{A,B\}\) and \(\beta\neq\alpha\),
\[
T_\alpha(F_A^\#,F_B^\#)(t,x,v)
:=F_{\alpha0}(x,v)
+\int_0^t
\Bigl[
Q^{\alpha\alpha\#}(F_\alpha,F_\alpha)
+
Q^{\alpha\beta\#}(F_\alpha,F_\beta)
\Bigr](s,x,v)\,ds.
\]
Then, we will show that the map $T(F_A^{\#},F_B^{\#})$ is a contraction from $S_A\times S_B \longrightarrow S_A \times S_B$, First, we present several estimates for the first-order derivatives of the collision operators.

\begin{lemma}\label{bounds for velocity derivatives of the collision operator}
Suppose that the restitution coefficient satisfies $({\mathcal F}_A1)- ({\mathcal F}_A2)$, and let $(f,g)\in S_\alpha \times S_\beta$, then there exists a constant  
$C_{\alpha \beta} =  C_{\alpha\beta}( m_\alpha,m_\beta,p,q, \|B_{\alpha\beta}\|_{L^\infty(0,\infty)}) >0$ such that 
\[
\left\|\int_0^t Q^{\alpha\beta\#}_{+}(f,\nabla_v g)(\tau)\,d\tau\right\|_\alpha
\le
C_{\alpha\beta}\,\|f\|_\alpha\,\|\nabla_v g\|_\beta, \quad  t\ge 0.
\]
Here \(Q^{\alpha\beta\#}_{+}(f,\nabla_v g)\) is understood componentwise.
\end{lemma}
\begin{proof}
Since the proof of Lemma~\ref{bounds on the collision operator}
relies only on the zeroth-order Maxwellian bounds, the same
argument applies to vector-valued inputs. Using the triangle
inequality for the Euclidean norm, we obtain
\[
\int_0^t
\bigl|Q^{\alpha\beta\#}_{+}(f,\nabla_v g)(\tau,x,v)\bigr|
\,d\tau
\le
C_{\alpha\beta}\|f\|_\alpha
\|\nabla_v g\|_\beta M_\alpha(x,v).
\]
The desired estimate follows by dividing by $M_\alpha(x,v)$
and taking the supremum over $t\ge0$ and $(x,v)\in\mathbb R^6$.
\end{proof}
Similarly, we obtain an estimate for the spatial derivative term.

\begin{lemma}\label{bounds for spatial derivatives of the collision operator}
Suppose that the restitution coefficient satisfies $({\mathcal F}_A1)- ({\mathcal F}_A2)$, and let \((f,g)\in S_\alpha \times S_\beta\). Then there exists a positive constant 
$C_{\alpha\beta} = C_{\alpha\beta}(m_\alpha,m_\beta,p,q, \|B_{\alpha\beta}\|_{L^\infty(0,\infty)})$ such that 
\[
\left\|\int_0^t Q^{\alpha\beta\#}_{+}(f,\nabla_x g)(\tau)\,d\tau\right\|_\alpha
\le
C_{\alpha\beta}\,\|f\|_\alpha\,\|\nabla_x g\|_\beta, \quad t > 0.
\]
Here \(Q^{\alpha\beta\#}_{+}(f,\nabla_x g)\) is understood componentwise.
\end{lemma}
\begin{remark}
Equivalently, for every \((x,v)\in\mathbb{R}^3\times\mathbb{R}^3\),
\[
\Biggl[
\sum_{i=1}^3
\biggl(
\int_0^t Q^{\alpha\beta\#}_{+}(f,\partial_{x_i}g)(\tau,x,v)\,d\tau
\biggr)^2
\Biggr]^{1/2}
\le
C_{\alpha\beta}\,\|f\|_\alpha\,\|\nabla_x g\|_\beta\,M_\alpha(x,v).
\]
\end{remark}
\vspace{0.5cm}
\noindent We set
\[
r=r(u,\omega):=\vartheta(|u\cdot \omega|), \quad 
\mathcal K_{\alpha\beta}(u,\omega)
:=
\frac{|u\cdot\omega|}{e(r)J(r)}.
\]

\begin{lemma} \label{lem:reg-derivative-collision}
Suppose that the restitution coefficient satisfies $({\mathcal F}_A1)- ({\mathcal F}_A2)$, and let $(F_\alpha^{\#},F_\beta^{\#})\in S_\alpha\times S_\beta$. Then the following assertions hold. 
\begin{enumerate}
\item
The quantities $Q^{\alpha\beta\#}(F_\alpha,F_\beta),~~
\nabla_x Q^{\alpha\beta\#}(F_\alpha,F_\beta),~~
\nabla_v Q^{\alpha\beta\#}(F_\alpha,F_\beta)$ are continuous on $\mathbb R_+\times\mathbb R^6$. 
\vspace{0.1cm}
\item
For each $j=1,2,3$, the following relations hold pointwise  on
$\mathbb R_+\times\mathbb R^6$:
\[
\partial_{x_j}Q^{\alpha\beta\#}(F_\alpha,F_\beta)
=
Q^{\alpha\beta\#}(\partial_{x_j}F_\alpha,F_\beta)
+
Q^{\alpha\beta\#}(F_\alpha,\partial_{x_j}F_\beta),
\]
\[
\partial_{v_j}Q^{\alpha\beta\#}(F_\alpha,F_\beta)
=
Q^{\alpha\beta\#}(\partial_{v_j}F_\alpha,F_\beta)
+
Q^{\alpha\beta\#}(F_\alpha,\partial_{v_j}F_\beta).
\]
\end{enumerate}
\end{lemma}
\begin{proof}
We split the proof into several steps for the gain and loss parts one by one. \newline

\noindent $\bullet$~Step A.1 (Continuity of the gain part):~We set
\[
X'(x,v,u,\omega):=x+t(v-v'),\quad
X_*'(x,v,u,\omega):=x+t(v-v_*').
\]
Since $(F_\alpha^{\#},F_\beta^{\#})\in S_\alpha\times S_\beta$, we have
\[
|F_\alpha^{\#}(t,X',v')|
\le \|F_\alpha^{\#}\|_\alpha\,M_\alpha(X',v'),
\quad
|F_\beta^{\#}(t,X_*',v_*')|
\le \|F_\beta^{\#}\|_\beta\,M_\beta(X_*',v_*').
\]
Using momentum conservation and the dissipation identity for the inverse collision, one obtains
\[
M_\alpha(X',v')M_\beta(X_*',v_*')
\le
M_\alpha(x,v)\,
e^{-m_\beta q|v-u|^2}\,
e^{-m_\beta p|x+tu|^2}\,
e^{-c_{\alpha\beta}(1-e(r)^2)r^2}.
\]
Hence, we have
\begin{align*}
\begin{aligned}
& \int_{\mathbb S^2}
\mathcal K_{\alpha\beta}(u,\omega)\,
|F_\alpha^{\#}(t,X',v')F_\beta^{\#}(t,X_*',v_*')|\,d\omega \\
& \hspace{1cm} \le
\|F_\alpha^{\#}\|_\alpha \|F_\beta^{\#}\|_\beta
M_\alpha(x,v)e^{-m_\beta q|v-u|^2}
\int_{\mathbb S^2}
\frac{|u\cdot\omega|}{e(r)J(r)}
e^{-c_{\alpha\beta}(1-e(r)^2)r^2}\,d\omega \\
&  \hspace{1cm} =
\|F_\alpha^{\#}\|_\alpha \|F_\beta^{\#}\|_\beta
M_\alpha(x,v)e^{-m_\beta q|v-u|^2}\,
|u|\,B_{\alpha\beta}(|u|).
\end{aligned}
\end{align*}
Since $B_{\alpha\beta}\in L^\infty(0,\infty)$ by Lemma~\ref{lem:Bab-bound}, we obtain
\[
\int_{\mathbb S^2}
\mathcal K_{\alpha\beta}(u,\omega)\,
|F_\alpha^{\#}(t,X',v')F_\beta^{\#}(t,X_*',v_*')|\,d\omega
\le
C\,M_\alpha(x,v)\,|u|\,e^{-m_\beta q|v-u|^2},
\]
and the right-hand side belongs to $L^1(\mathbb R^3_u)$.
Since the integrand is pointwise continuous in $(t,x,v)$, the dominated convergence
theorem yields
\[
Q^{\alpha\beta\#}_{+}(F_\alpha,F_\beta)\in
C(\mathbb R_+\times\mathbb R^6).
\]
\noindent $\bullet$~Step A.2 (Differentiation with respect to $x$):~For each $j=1,2,3$, the kernel $\mathcal K_{\alpha\beta}(u,\omega)$ is independent of $x$,
hence
\begin{align*}
\begin{aligned}
& \partial_{x_j}
\Bigl(
F_\alpha^{\#}(t,X',v')F_\beta^{\#}(t,X_*',v_*')
\Bigr)  \\
& \hspace{1cm} =
\partial_{x_j}F_\alpha^{\#}(t,X',v')\,F_\beta^{\#}(t,X_*',v_*')
+
F_\alpha^{\#}(t,X',v')\,\partial_{x_j}F_\beta^{\#}(t,X_*',v_*').
\end{aligned}
\end{align*}
Moreover, by the same estimate as above, with
$\|F_\alpha^{\#}\|_\alpha$ replaced by $\|\partial_{x_j}F_\alpha^{\#}\|_\alpha$
or $\|F_\beta^{\#}\|_\beta$ replaced by $\|\partial_{x_j}F_\beta^{\#}\|_\beta$, the
$\omega$-integrated derivative integrand is dominated by an $L^1(\mathbb R^3_u)$ function.
Therefore, differentiation under the integral sign is justified, and
\[
\partial_{x_j}Q^{\alpha\beta\#}_{+}(F_\alpha,F_\beta)
=
Q^{\alpha\beta\#}_{+}(\partial_{x_j}F_\alpha,F_\beta)
+
Q^{\alpha\beta\#}_{+}(F_\alpha,\partial_{x_j}F_\beta).
\]
Again, we apply the dominated convergence theorem to the differentiated integrand to get
\[
\partial_{x_j}Q^{\alpha\beta\#}_{+}(F_\alpha,F_\beta)
\in C(\mathbb R_+\times\mathbb R^3\times\mathbb R^3).
\]
\noindent $\bullet$~Step A.3 (Differentiation with respect to $v$):~
The crucial point is that, in the $u$-representation,
\[
r=\vartheta(|u\cdot\omega|),\quad
\mathcal K_{\alpha\beta}(u,\omega),
\quad
v-v',
\quad
v-v_*'
\]
all depend only on $(u,\omega)$, not on the base point $v$.
Equivalently, for fixed $(u,\omega)$,
\[
v'=v+\Phi_{\alpha\beta}(u,\omega),\quad
v_*'=v+\Phi_{\alpha\beta}^*(u,\omega)
\]
for suitable functions $\Phi_{\alpha\beta},\Phi_{\alpha\beta}^*$ independent of $v$.
Hence, we have
\[
\partial_{v_j}X'(x,v,u,\omega)=0,
\quad
\partial_{v_j}X_*'(x,v,u,\omega)=0,
\quad
\partial_{v_j}v' = e_j,
\quad
\partial_{v_j}v_*' = e_j.
\]
Therefore, we have
\begin{align*}
\begin{aligned}
& \partial_{v_j}
\Bigl(
F_\alpha^{\#}(t,X',v')F_\beta^{\#}(t,X_*',v_*')
\Bigr) \\
& \hspace{1cm} =
\partial_{v_j}F_\alpha^{\#}(t,X',v')\,F_\beta^{\#}(t,X_*',v_*')
+
F_\alpha^{\#}(t,X',v')\,\partial_{v_j}F_\beta^{\#}(t,X_*',v_*').
\end{aligned}
\end{align*}
Arguing as in Step A.2 and using the boundedness of
$B_{\alpha\beta}$, we may differentiate under the
integral sign to obtain
\[
\partial_{v_j}Q^{\alpha\beta\#}_{+}(F_\alpha,F_\beta)
=
Q^{\alpha\beta\#}_{+}(\partial_{v_j}F_\alpha,F_\beta)
+
Q^{\alpha\beta\#}_{+}(F_\alpha,\partial_{v_j}F_\beta),
\]
and
\[
\partial_{v_j}Q^{\alpha\beta\#}_{+}(F_\alpha,F_\beta)
\in C(\mathbb R_+\times\mathbb R^3\times\mathbb R^3).
\]

\vspace{0.2cm}

\noindent $\bullet$~Step B (The loss part):~For the loss operator,
\[
Q^{\alpha\beta\#}_{-}(F_\alpha,F_\beta)(t,x,v)
=
F_\alpha^{\#}(t,x,v)
\int_{\mathbb R^3}\int_{\mathbb S^2}
|u\cdot\omega|\,F_\beta^{\#}(t,x+tu,v-u)\,d\omega\,du,
\]
the same argument is simpler, since the kernel is merely $|u\cdot\omega|$.
Using
\[
|F_\beta^{\#}(t,x+tu,v-u)|
\le
\|F_\beta^{\#}\|_\beta\,M_\beta(x+tu,v-u),
\]
one gets an $L^1(\mathbb R^3_u)$ majorant of the form
\[
C\,|u|\,e^{-m_\beta q|v-u|^2},
\]
which is sufficient to justify continuity and differentiation under the integral sign.
Consequently,
\[
Q^{\alpha\beta\#}_{-}(F_\alpha,F_\beta),\quad
\nabla_x Q^{\alpha\beta\#}_{-}(F_\alpha,F_\beta),\quad
\nabla_v Q^{\alpha\beta\#}_{-}(F_\alpha,F_\beta)
\in C(\mathbb R_+\times\mathbb R^6),
\]
and
\begin{align*}
\begin{aligned}
& \partial_{x_j}Q^{\alpha\beta\#}_{-}(F_\alpha,F_\beta)
=
Q^{\alpha\beta\#}_{-}(\partial_{x_j}F_\alpha,F_\beta)
+
Q^{\alpha\beta\#}_{-}(F_\alpha,\partial_{x_j}F_\beta), \\
& \partial_{v_j}Q^{\alpha\beta\#}_{-}(F_\alpha,F_\beta)
=
Q^{\alpha\beta\#}_{-}(\partial_{v_j}F_\alpha,F_\beta)
+
Q^{\alpha\beta\#}_{-}(F_\alpha,\partial_{v_j}F_\beta).
\end{aligned}
\end{align*}
Finally, we combine estimates for the gain and loss parts to derive 
\[
Q^{\alpha\beta\#}(F_\alpha,F_\beta),\quad
\nabla_x Q^{\alpha\beta\#}(F_\alpha,F_\beta),\quad
\nabla_v Q^{\alpha\beta\#}(F_\alpha,F_\beta)
\in {\mathcal C}(\mathbb R_+\times\mathbb R^6),
\]
and the two Leibniz-type identities hold componentwise.
\end{proof}
For later use, we set
\[
C_{\mathrm{sum}}:=\sum_{\alpha,\beta\in\{A,B\}}C_{\alpha\beta}.
\]
\begin{lemma}\label{lem:T_C1_and_estimates}
Suppose that the initial data satisfy
\[
F_{\alpha0}\in C^1(\mathbb{R}^6),\qquad
\left|\!\left|\!\left|F_{\alpha0}\right|\!\right|\!\right|_\alpha
<\infty,\qquad \alpha\in\{A,B\}.
\]
Let $(F_A^\#,F_B^\#)\in S_A\times S_B$. Then the following assertions hold.

\begin{enumerate}
\item The components of $T$ defined in \eqref{D-0}
satisfy
\[
T(F_A^\#,F_B^\#)
\in C^1(\mathbb{R}_+\times\mathbb{R}^6;\mathbb{R}^2).
\]

\item For each $\alpha\in\{A,B\}$, we have
\begin{equation}\label{1}
\left|\!\left|\!\left|
T_\alpha(F_A^\#,F_B^\#)
\right|\!\right|\!\right|_\alpha \le
\left|\!\left|\!\left|F_{\alpha0}\right|\!\right|\!\right|_\alpha
+
5\sum_{\beta\in\{A,B\}}C_{\alpha\beta}
\left|\!\left|\!\left|F_\alpha^\#\right|\!\right|\!\right|_\alpha
\left|\!\left|\!\left|F_\beta^\#\right|\!\right|\!\right|_\beta.
\end{equation}

\item For any two pairs
$(F_{A1}^\#,F_{B1}^\#),(F_{A2}^\#,F_{B2}^\#)
\in S_A\times S_B$,
we have
\begin{align}\label{2}
\begin{aligned}
&\left|\!\left|\!\left|
T(F_{A1}^\#,F_{B1}^\#)-T(F_{A2}^\#,F_{B2}^\#)
\right|\!\right|\!\right| \\
& \hspace{1cm} \le
5C_{\mathrm{sum}}
\left(
\sum_{\alpha\in\{A,B\}}\sum_{i=1}^2
\left|\!\left|\!\left|F_{\alpha i}^\#\right|\!\right|\!\right|_\alpha
\right) 
\left(
\sum_{\alpha\in\{A,B\}}
\left|\!\left|\!\left|
F_{\alpha1}^\#-F_{\alpha2}^\#
\right|\!\right|\!\right|_\alpha
\right).
\end{aligned}
\end{align}
\end{enumerate}
\end{lemma}
\begin{proof}
For simplicity, we define
\[
\mathcal Q^{\alpha\beta}(f,g)(t,x,v)
:=
\int_0^t Q^{\alpha\beta\#}(f,g)(s,x,v)\,ds.
\]
\noindent (i)~We claim that 
\begin{equation} \label{D-1}
T(F_A^\#,F_B^\#)\in {\mathcal C}^1(\mathbb R_+\times\mathbb R^6).
\end{equation}
\noindent {\it Proof of \eqref{D-1}}:~By Lemma~\ref{lem:reg-derivative-collision}, for \(\partial\in\{\partial_{x_j},\partial_{v_j}\}\) we have
    \begin{align}
    \begin{aligned} \label{D-2}
        & \hspace{-0.5cm} \partial\Bigg(F_{\alpha0}(x,v)+\int_{0}^{t}\Big(Q^{\alpha\alpha\#}(F_\alpha,F_\alpha)+Q^{\alpha\beta\#}(F_\alpha,F_\beta)\Big)\,ds\Bigg) = \partial F_{\alpha0}(x,v) \\
        &\hspace{-0.5cm}  +\int_{0}^{t}\Big(Q^{\alpha\alpha\#}(F_\alpha,\partial F_\alpha)+Q^{\alpha\alpha\#}(\partial F_\alpha,F_\alpha) +Q^{\alpha\beta\#}(F_\alpha,\partial F_\beta)+Q^{\alpha\beta\#}(\partial F_\alpha,F_\beta)\Big)\,ds .
  \end{aligned}
    \end{align}
Moreover, we have
    \begin{align}
    \begin{aligned} \label{D-3}
        &\partial_t\Bigg(F_{\alpha0}(x,v)+\int_{0}^{t}\Big(Q^{\alpha\alpha\#}(F_\alpha,F_\alpha)+Q^{\alpha\beta\#}(F_\alpha,F_\beta)\Big)\,ds\Bigg)\\
        & \hspace{2.5cm} = Q^{\alpha\alpha\#}(F_\alpha,F_\alpha)(t,x,v)+Q^{\alpha\beta\#}(F_\alpha,F_\beta)(t,x,v).
   \end{aligned}
    \end{align}
Since all the terms on the right-hand side of \eqref{D-2} and \eqref{D-3} are continuous, we have the desired estimate \eqref{D-1}.  \newline

\noindent (ii)~We next establish a weighted ${\mathcal C}^1$-estimate
for $\mathcal Q^{\alpha\beta}$.
Combining the bilinear estimate in
Lemma~\ref{bounds on the collision operator}
with the derivative estimates in
Lemmas~\ref{bounds for velocity derivatives of the collision operator}
and \ref{bounds for spatial derivatives of the collision operator},
we obtain, for any $(f,g)\in S_\alpha\times S_\beta$,
\begin{align*}
\begin{aligned}
& \|\mathcal Q^{\alpha\beta}(f,g)\|_\alpha
\le
C_{\alpha\beta}\|f\|_\alpha\|g\|_\beta, \\
& \|\nabla_v \mathcal Q^{\alpha\beta}(f,g)\|_\alpha
\le
C_{\alpha\beta}\bigl(
\|f\|_\alpha\|\nabla_v g\|_\beta
+
\|\nabla_v f\|_\alpha\|g\|_\beta
\bigr), \\
&  \|\nabla_x \mathcal Q^{\alpha\beta}(f,g)\|_\alpha
\le
C_{\alpha\beta}\bigl(
\|\nabla_x f\|_\alpha\|g\|_\beta
+
\|f\|_\alpha\|\nabla_x g\|_\beta
\bigr).
\end{aligned}
\end{align*}
Therefore, we have
\[
\begin{aligned}
|||\mathcal Q^{\alpha\beta}(f,g)|||_\alpha
&=
\|\mathcal Q^{\alpha\beta}(f,g)\|_\alpha
+
\|\nabla_x \mathcal Q^{\alpha\beta}(f,g)\|_\alpha
+
\|\nabla_v \mathcal Q^{\alpha\beta}(f,g)\|_\alpha \\
&\le
C_{\alpha\beta}\|f\|_\alpha\|g\|_\beta
+
C_{\alpha\beta}\bigl(
\|\nabla_x f\|_\alpha\|g\|_\beta
+
\|f\|_\alpha\|\nabla_x g\|_\beta
\bigr) \\
&\quad
+
C_{\alpha\beta}\bigl(
\|\nabla_v f\|_\alpha\|g\|_\beta
+
\|f\|_\alpha\|\nabla_v g\|_\beta
\bigr) \\
&\le
5C_{\alpha\beta}\,|||f|||_\alpha\,|||g|||_\beta.
\end{aligned}
\]
We apply this estimate with \((f,g)=(F_\alpha,F_\alpha)\) and \((f,g)=(F_\alpha,F_\beta)\) to find the estimate  \eqref{1}:
\begin{align*}
\begin{aligned}
&|||F_{\alpha0}(x,v)+\int_{0}^{t}\Big(Q^{\alpha\alpha\#}(F_\alpha,F_\alpha)+Q^{\alpha\beta\#}(F_\alpha,F_\beta)\Big)\,ds|||_\alpha\\
& \hspace{1cm} \le
|||F_{\alpha0}|||_\alpha
+
|||\mathcal Q^{\alpha\alpha}(F_\alpha,F_\alpha)|||_\alpha
+
|||\mathcal Q^{\alpha\beta}(F_\alpha,F_\beta)|||_\alpha \\
& \hspace{1cm} \le
|||F_{\alpha0}|||_\alpha
+
5C_{\alpha\alpha}\,|||F_\alpha^\#|||_\alpha^2
+
5C_{\alpha\beta}\,|||F_\alpha^\#|||_\alpha\,|||F_\beta^\#|||_\beta.
\end{aligned}
\end{align*}
\noindent (iii)~Now, we study the Lipschitz estimate of $ T(F_{A1}^\#,F_{B1}^\#)$. First, we set 
\[
\Delta_A:=F_{A1}^\#-F_{A2}^\#,\qquad
\Delta_B:=F_{B1}^\#-F_{B2}^\#.
\]
Then, we have
\[
\begin{aligned}
&T_A(F_{A1}^\#,F_{B1}^\#)-T_A(F_{A2}^\#,F_{B2}^\#) \\
&\qquad=
\mathcal Q^{AA}(F_{A1},\Delta_A)
+
\mathcal Q^{AA}(\Delta_A,F_{A2})
+
\mathcal Q^{AB}(F_{A1},\Delta_B)
+
\mathcal Q^{AB}(\Delta_A,F_{B2}).
\end{aligned}
\]
Similarly, we have
\[
\begin{aligned}
&T_B(F_{A1}^\#,F_{B1}^\#)-T_B(F_{A2}^\#,F_{B2}^\#) \\
&\qquad=
\mathcal Q^{BB}(F_{B1},\Delta_B)
+
\mathcal Q^{BB}(\Delta_B,F_{B2})
+
\mathcal Q^{BA}(F_{B1},\Delta_A)
+
\mathcal Q^{BA}(\Delta_B,F_{A2}).
\end{aligned}
\]
Next, we use the estimate established in (ii) to get 
\begin{align}
\begin{aligned} \label{D-4}
&|||T_A(F_{A1}^\#,F_{B1}^\#)-T_A(F_{A2}^\#,F_{B2}^\#)|||_A \\
& \hspace{1cm} \le
5C_{AA}\bigl(
|||F_{A1}^\#|||_A+|||F_{A2}^\#|||_A
\bigr)\,|||F_{A1}^\#-F_{A2}^\#|||_A \\
&  \hspace{1cm} +
5C_{AB}\Bigl(
|||F_{A1}^\#|||_A\,|||F_{B1}^\#-F_{B2}^\#|||_B
+
|||F_{B2}^\#|||_B\,|||F_{A1}^\#-F_{A2}^\#|||_A
\Bigr),
\end{aligned}
\end{align}
and
\begin{align} 
\begin{aligned} \label{D-5}
&|||T_B(F_{A1}^\#,F_{B1}^\#)-T_B(F_{A2}^\#,F_{B2}^\#)|||_B \\
& \hspace{1cm} \le
5C_{BB}\bigl(
|||F_{B1}^\#|||_B+|||F_{B2}^\#|||_B
\bigr)\,|||F_{B1}^\#-F_{B2}^\#|||_B \\
&\hspace{1.2cm}
+
5C_{BA}\Bigl(
|||F_{B1}^\#|||_B\,|||F_{A1}^\#-F_{A2}^\#|||_A
+
|||F_{A2}^\#|||_A\,|||F_{B1}^\#-F_{B2}^\#|||_B
\Bigr).
\end{aligned}
\end{align}
We combine  \eqref{D-4}, \eqref{D-5} and
\[
|||(G_A,G_B)|||=|||G_A|||_A+|||G_B|||_B
\]
to derive the desired estimate \eqref{2}. 
\end{proof}

\subsubsection{ Proof of Theorem ~\ref{thm:existence}} \label{sec:4.1.2}
Suppose that 
    \[\left|\!\left|\!\left|F_{A0}\right|\!\right|\!\right|_A \le \frac{\delta_A}{2},\quad \left|\!\left|\!\left|F_{B0}\right|\!\right|\!\right|_B \le \frac{\delta_B}{2}, \quad (F_A^\#,F_B^\#)\in S_{A\delta_A}\times S_{B\delta_B}, \]
where positive constants $\delta_A$ and $\delta_B$ are chosen such that
    \begin{equation}\label{pf:smallness}
        10C_{\mathrm{sum}}
        (\delta_A+\delta_B)<1.
    \end{equation}   
Then, it follows from Lemma~\ref{lem:T_C1_and_estimates} that for $\alpha\in\{A,B\}$ and $\beta\neq\alpha$,
    \begin{align}
    \begin{aligned}  \label{pf:map-est}
    & \left|\!\left|\!\left|F_{\alpha0}(x,v)+\int_{0}^{t}\Big(Q^{\alpha\alpha\#}(F_\alpha,F_\alpha)+Q^{\alpha\beta\#}(F_\alpha,F_\beta)\Big)\,ds\right|\!\right|\!\right|_\alpha \\
    & \hspace{1cm} \le \frac{\delta_\alpha}{2}+5C_{\alpha\alpha}\delta_\alpha^{2}+5C_{\alpha\beta}\delta_\alpha\delta_\beta.
   \end{aligned}
    \end{align}
For any $(F_{A1}^\#,F_{B1}^\#),(F_{A2}^\#,F_{B2}^\#)\in S_{A\delta_A}\times S_{B\delta_B}$,
    \begin{align}
    \begin{aligned} \label{pf:contr-est}
       & \left|\!\left|\!\left|T(F_{A1}^\#,F_{B1}^\#)-T(F_{A2}^\#,F_{B2}^\#)\right|\!\right|\!\right| \\
       & \hspace{1cm} \le \; 10C_{\mathrm{sum}}(\delta_A+\delta_B) \Bigl(\left|\!\left|\!\left|F_{A1}^\#-F_{A2}^\#\right|\!\right|\!\right|_A+\left|\!\left|\!\left|F_{B1}^\#-F_{B2}^\#\right|\!\right|\!\right|_B\Bigr).
    \end{aligned}
    \end{align}
Then \eqref{pf:map-est} implies $T\bigl(S_{A\delta_A}\times S_{B\delta_B}\bigr)\subseteq S_{A\delta_A}\times S_{B\delta_B}$, and \eqref{pf:contr-est} together with \eqref{pf:smallness} shows that $T$ is a contraction on $S_{A\delta_A}\times S_{B\delta_B}$. therefore, by the Banach fixed-point theorem, $T$ admits a unique fixed point $(F_A^\#,F_B^\#)\in S_{A\delta_A}\times S_{B\delta_B}$. Finally, Lemma~\ref{lem:T_C1_and_estimates} yields
    \[
    (F_A^\#,F_B^\#)\in
    C^1(\mathbb{R}_+\times\mathbb{R}^3\times\mathbb{R}^3)
    \times
    C^1(\mathbb{R}_+\times\mathbb{R}^3\times\mathbb{R}^3),
    \]
    and hence $(F_A^\#,F_B^\#)$ is a classical solution of \eqref{UUequ}. This completes the proof.

\subsection{Nonnegativity of classical solutions} \label{sec:4.2}
In this subsection,  we present a proof of Theorem \ref{thm:positivity} on the nonnegativity of the classical solutions whose existence is guaranteed by the previous subsection. 

\subsubsection{Preparatory estimates}  \label{sec:4.2.1}
In this part, we present several estimates to be used in the proof of the second main result. \newline

For this, we first discuss the Kaniel-Shinbrot scheme \cite{KanielShinbrot1978} for \eqref{UUequ}, we use \eqref{Boltz.Ope.} to rewrite \eqref{UUequ} as
\begin{equation*}
\begin{cases} \label{D-6}
\displaystyle  \partial_tF_A+v\cdot \nabla_x F_A +F_A\left [ R^{AA}(F_A)+R^{AB}(F_B) \right ]  &= Q^{AA}_+(F_A,F_A)+Q^{AB}_+(F_A,F_B),\\
\displaystyle   \partial_tF_B+v\cdot \nabla_x F_B +F_B\left [ R^{BB}(F_B)+R^{BA}(F_A) \right ]  &= Q^{BB}_+(F_B,F_B)+Q^{BA}_+(F_B,F_A),
\end{cases}
\end{equation*}
and define four sequences $\left \{ u_A^k \right \},\left \{ l_A^k \right \},\left \{ u_B^k \right \},\left \{ l_B^k \right \},k\ge 1$ as the solutions of the following linear system:
\begin{equation}
\hspace{-0.85cm}
\begin{cases} \label{linear system}
\displaystyle \frac{\mathrm{d}}{\mathrm{d}t} \, l_A^{(k+1)\#}
+ l_A^{(k+1)\#}\Bigl( R^{AA\#}(u_A^k) + R^{AB\#}(u_B^k) \Bigr)
= Q^{AA\#}_+\!\bigl(l_A^k,l_A^k\bigr) + Q^{AB\#}_+\!\bigl(l_A^k,l_B^k\bigr), \\[2pt]
\displaystyle \frac{\mathrm{d}}{\mathrm{d}t} \, u_A^{(k+1)\#}
+ u_A^{(k+1)\#}\Bigl( R^{AA\#}(l_A^k) + R^{AB\#}(l_B^k) \Bigr)
= Q^{AA\#}_+\!\bigl(u_A^k,u_A^k\bigr) + Q^{AB\#}_+\!\bigl(u_A^k,u_B^k\bigr), \\[2pt]
\displaystyle \frac{\mathrm{d}}{\mathrm{d}t} \, l_B^{(k+1)\#}
+ l_B^{(k+1)\#}\Bigl( R^{BB\#}(u_B^k) + R^{BA\#}(u_A^k) \Bigr)
= Q^{BB\#}_+\!\bigl(l_B^k,l_B^k\bigr) + Q^{BA\#}_+\!\bigl(l_B^k,l_A^k\bigr), \\[2pt]
\displaystyle \frac{\mathrm{d}}{\mathrm{d}t} \, u_B^{(k+1)\#}
+ u_B^{(k+1)\#}\Bigl( R^{BB\#}(l_B^k) + R^{BA\#}(l_A^k) \Bigr)
= Q^{BB\#}_+\!\bigl(u_B^k,u_B^k\bigr) + Q^{BA\#}_+\!\bigl(u_B^k,u_A^k\bigr), \\[4pt]
\displaystyle l_A^{(k+1)\#}(0,x,v)=u_A^{(k+1)\#}(0,x,v) =F_{A0}, \quad  l_B^{(k+1)\#}(0,x,v)=u_B^{(k+1)\#}(0,x,v) =F_{B0},
\end{cases}
\end{equation}
Next, we assume that initial data and initial iterations satisfy the following set of conditions:~for $\alpha \in \{A, B \}$, 
\begin{itemize}
\item
$({\mathcal F}_C1)$:~Initial data satisfy 
\begin{equation} \label{D-6-0}
 F_{\alpha0}\in {\mathcal C}^{1}(\mathbb{R}^{6}),\quad F_{\alpha0}\ge 0,\quad \||F_{\alpha0}\||_{\alpha}\le \frac{\delta_{\alpha}}{2}.
\end{equation}
\item
$({\mathcal F}_C2)$:~ Initial iterate satisfy 
\begin{equation*}  \label{eq:init-order}
 l^{0\#}_{\alpha},\,u^{0\#}_{\alpha}\in S'_{\alpha\delta_{\alpha}}, \quad    0\le l^{0\#}_{\alpha}\le l^{1\#}_{\alpha}\le u^{1\#}_{\alpha}\le u^{0\#}_{\alpha}.
\end{equation*}
\end{itemize}

\vspace{0.2cm}

Next, we present estimates on the approximate solutions $\left \{ u_A^k \right \},\left \{ l_A^k \right \},\left \{ u_B^k \right \},\left \{ l_B^k \right \},k\ge 1$ which are constructed by the above iteration scheme.
\begin{proposition}\label{Existence, uniqueness, monotonicity, and convergence of the iteration}
Suppose that the framework $({\mathcal F}_C1) - ({\mathcal F}_C2)$ hold, and iterates $\{ u_A^k, l_A^k, u_B^k, l_B^k \},~k\ge 1$ satisfy the following assertions:
\begin{enumerate}
\item
 For every $k\ge 1$, the linear system \eqref{linear system} admits a unique solution such that 
   \begin{equation}\label{eq:mono-order}
    l^{k\#}_{\alpha},\,u^{k\#}_{\alpha}\in S'_{\alpha\delta_{\alpha}}, \quad      0\le l^{(k-1)\#}_{\alpha}\le l^{k\#}_{\alpha}\le u^{k\#}_{\alpha}\le u^{(k-1)\#}_{\alpha}, \quad k\ge 1.
    \end{equation}
  \item  
The sequences $\{l^{k\#}_{\alpha}\}_{k\ge 1}$ and $\{u^{k\#}_{\alpha}\}_{k\ge 1}$ satisfy the pointwise limits $\{l_\alpha^\#,  u_\alpha^\# \}$:
 \[
 \begin{cases} 
\displaystyle  \exists~l_\alpha^\#(t,x,v)=\lim_{k\longrightarrow \infty  } l_\alpha^{k\#}(t,x,v),\quad  (t,x,v)\in[0,T]\times\mathbb R^6, \\
\displaystyle \exists~u_\alpha^\#(t,x,v)=\lim_{k\longrightarrow \infty} u_\alpha^{k\#}(t,x,v),  \\
\displaystyle  0\le l_\alpha^\#\le u_\alpha^\#, \quad \|l_\alpha^\sharp\|_\alpha\le \delta_\alpha,\quad \|u_\alpha^\sharp\|_\alpha\le \delta_\alpha.
\end{cases}
\]
 \end{enumerate}   
\end{proposition}
\begin{proof}
\noindent (i)~We use mathematical induction. Since initial step is valid due to initial set-up \eqref{eq:mono-order}, it suffices to check the inductive step. 

Suppose that
    \begin{align*}
        0\le l^{(k-1)\#}_{\alpha}\le l^{k\#}_{\alpha}\le u^{k\#}_{\alpha}\le u^{(k-1)\#}_{\alpha}, \quad l^{k\#}_{\alpha},\,u^{k\#}_{\alpha}\in S'_{\alpha\delta_{\alpha}}
    \end{align*}
    Then it is easy to see that for $\alpha,\beta\in\{A,B\}$ and $\beta\neq\alpha$,
    \begin{align}
        \int_{0}^{t}R^{\alpha \alpha \#}(u_\alpha^k)+R^{\alpha \beta \#}(u_\beta^k)d\tau &\le \int_{0}^{t}R^{\alpha \alpha \#}(u_\alpha^{k-1})+R^{\alpha \beta \#}(u_\beta^{k-1})d\tau,\\
        Q^{\alpha \alpha \#}_+(l_\alpha^k,l_\alpha^k)+Q^{\alpha \beta \#}_+(l_\alpha^k,l_\beta^k) &\ge Q^{\alpha \alpha \#}_+(l_\alpha^{k-1},l_\alpha^{k-1})+Q^{\alpha \beta \#}_+(l_\alpha^{k-1},l_\beta^{k-1}).
    \end{align}
    We now present the solution to \eqref{linear system} as follows.
    \begin{align} 
    \begin{aligned} \label{solution of a linear system}
 \hspace{-0.5cm}  l_{\alpha}^{k\#}
&= F_{\alpha0}\,
\exp\!\left(
-\int_{0}^{t}\Bigl(
R^{\alpha\alpha\#}\!\big(u_\alpha^{k-1}\big)
+R^{\alpha\beta\#}\!\big(u_\beta^{k-1}\big)
\Bigr)\,d\tau
\right)  \\
 \hspace{-0.5cm}  &\quad
+\int_{0}^{t}
\exp\!\left(
-\int_{\tau}^{t}\Bigl(
R^{\alpha\alpha\#}\!\big(u_\alpha^{k-1}\big)
+R^{\alpha\beta\#}\!\big(u_\beta^{k-1}\big)
\Bigr)\,ds
\right)
\left[
\begin{aligned}
&Q_{+}^{\alpha\alpha\#}\!\big(l_\alpha^{k-1},l_\alpha^{k-1}\big)\\
&\quad +\,Q_{+}^{\alpha\beta\#}\!\big(l_\alpha^{k-1},l_\beta^{k-1}\big)
\end{aligned}
\right] d\tau
\end{aligned}
\end{align}
and
\begin{align}
\begin{aligned} \label{DD-0}
l_{\alpha}^{(k+1)\#}
&= F_{\alpha0}\,
\exp\!\left(
-\int_{0}^{t}\Bigl(
R^{\alpha\alpha\#}\!\big(u_\alpha^{k}\big)
+R^{\alpha\beta\#}\!\big(u_\beta^{k}\big)
\Bigr)\,d\tau
\right) \\
&\quad
+\int_{0}^{t}
\exp\!\left(
-\int_{\tau}^{t}\Bigl(
R^{\alpha\alpha\#}\!\big(u_\alpha^{k}\big)
+R^{\alpha\beta\#}\!\big(u_\beta^{k}\big)
\Bigr)\,ds
\right)
\left[
\begin{aligned}
&Q_{+}^{\alpha\alpha\#}\!\big(l_\alpha^{k},l_\alpha^{k}\big)\\
& +\,Q_{+}^{\alpha\beta\#}\!\big(l_\alpha^{k},l_\beta^{k}\big)
\end{aligned}
\right] d\tau.
\end{aligned}
    \end{align}
This shows the monotone increasing property of the sequence $\left \{ l_\alpha^{k\#} \right \}$. Next, we use Lemma~\ref{bounds on the collision operator} to see that
    \begin{align*}
        l_\alpha^{(k+1)\#} &\le F_{\alpha0}+\int_{0}^{t}\left [ Q^{\alpha \alpha \#}_+(l_\alpha^{k},l_\alpha^{k})+Q^{\alpha \beta \#}_+(l_\alpha^{k},l_\beta^{k}) \right ] d\tau\\
        &\le \left [ \frac{\delta _\alpha}{2}+C_{\alpha \alpha }\left \| l_\alpha ^{k\#} \right \|^2_\alpha+C_{\alpha \beta }\bigl\| l_\alpha^{k\#} \bigr\|_\alpha\,\bigl\| l_\beta^{k\#} \bigr\|_\beta \right ]M_\alpha(x,v) 
    \end{align*}
Therefore, we have
\[ l_\alpha^{(k+1)\#}\in S'_{\alpha\delta _\alpha }. \]
The estimate for $\left \{ u_\alpha^{k\#} \right \}$ can be treated similarly. \newline
    
\noindent (ii)~Finally, each sequence $u_A^{k\#},l_A^{k\#},u_B^{k\#},l_B^{k\#}$ converges to $u_A^\#,l_A^\#,u_B^\#,l_B^\#$, due to the boundedness and monotonicity of the sequence. Moreover, we can pass to the limit to deduce the properties of the limiting function:
    \[
    0\le l_\alpha^\#\le u_\alpha^\#,\quad \|l_\alpha^\sharp\|_\alpha\le \delta_\alpha,\quad \|u_\alpha^\sharp\|_\alpha\le \delta_\alpha.
    \]
\end{proof}
In the next proposition,  we show that the limits of iterative sequences for species $A$ and $B$ not only exist but also coincide with each other.
\begin{proposition}\label{prop:positivity of mild solution}
For $T>0$, we assume that initial data satisfy the conditions in $({\mathcal F}_C1)$, and let $\{l_\alpha^{k\#}, u_\alpha^{k\#}\}_{k\ge1},~~\alpha\in\{A,B\}$ be the monotone sequences constructed in Proposition~\ref{Existence, uniqueness, monotonicity, and convergence of the iteration}, with pointwise limits:
\[
l_\alpha^\#(t,x,v):=\lim_{k\to\infty}l_\alpha^{k\#}(t,x,v),
\quad
u_\alpha^\#(t,x,v):=\lim_{k\to\infty}u_\alpha^{k\#}(t,x,v).
\]
where \(\delta_A,\delta_B>0\) are the small constants chosen in Theorem~\ref{thm:existence}.
Then, we have
\[
u_A^\#=l_A^\#,\qquad u_B^\#=l_B^\#.
\]
Moreover, the common limit is a mild solution to \eqref{UUequ}.
\end{proposition}

\begin{proof}
For \(\alpha\in\{A,B\}\), let \(\beta\in\{A,B\}\setminus\{\alpha\}\), and define
\[
X_\alpha:=\|u_\alpha^\#-l_\alpha^\#\|_\alpha.
\]
By Proposition~\ref{Existence, uniqueness, monotonicity, and convergence of the iteration}, one has
\[
0\le l_\gamma^\#\le u_\gamma^\#\le \delta_\gamma M_\gamma,
\qquad \gamma\in\{A,B\}.
\]

We first estimate the difference \(u_\alpha^\#-l_\alpha^\#\).
Passing to the limit in the upper and lower integral equations, we have
\[
\begin{cases}
\displaystyle u_\alpha^\#
=
F_{\alpha0}
+
\int_0^t
\Bigl[
Q_+^{\alpha\alpha\#}(u_\alpha,u_\alpha)
+
Q_+^{\alpha\beta\#}(u_\alpha,u_\beta)
-
u_\alpha^\#
\bigl(
R^{\alpha\alpha\#}(l_\alpha)
+
R^{\alpha\beta\#}(l_\beta)
\bigr)
\Bigr]\,d\tau, \\
\displaystyle 
l_\alpha^\#
=
F_{\alpha0}
+
\int_0^t
\Bigl[
Q_+^{\alpha\alpha\#}(l_\alpha,l_\alpha)
+
Q_+^{\alpha\beta\#}(l_\alpha,l_\beta)
-
l_\alpha^\#
\bigl(
R^{\alpha\alpha\#}(u_\alpha)
+
R^{\alpha\beta\#}(u_\beta)
\bigr)
\Bigr]\,d\tau.
\end{cases}
\]
Subtracting the two equations, we use the bilinearity of \(Q_+^{\alpha\beta\#}\)
and the linearity of \(R^{\alpha\beta\#}\) to obtain
\begin{align*}
\begin{aligned}
& u_\alpha^\#-l_\alpha^\# \\
&=
\int_0^t \Bigl[ Q_+^{\alpha\alpha\#}(u_\alpha,u_\alpha-l_\alpha)
+Q_+^{\alpha\alpha\#}(u_\alpha-l_\alpha,l_\alpha) +Q_+^{\alpha\beta\#}(u_\alpha,u_\beta-l_\beta)
+Q_+^{\alpha\beta\#}(u_\alpha-l_\alpha,l_\beta)\\
&+u_\alpha^\#\,R^{\alpha\alpha\#}(u_\alpha-l_\alpha)
+R^{\alpha\alpha\#}(u_\alpha)(l_\alpha^\#-u_\alpha^\#) +u_\alpha^\#\,R^{\alpha\beta\#}(u_\beta-l_\beta)
+R^{\alpha\beta\#}(u_\beta)(l_\alpha^\#-u_\alpha^\#)
\Bigr]\,d\tau.
\end{aligned}
\end{align*}
It follows from Lemma~\ref{bounds on the collision operator} that
\[
        \left |u_\alpha^\#-l_\alpha^\# \right|
        \le \Big[
        4C_{\alpha\alpha}\delta_\alpha\,\left\|u_\alpha^\#-l_\alpha^\#\right\|_\alpha
        +2C_{\alpha\beta}\delta_\alpha\,\left\|u_\beta^\#-l_\beta^\#\right\|_\beta 
        +2C_{\alpha\beta}\delta_\beta\,\left\|u_\alpha^\#-l_\alpha^\#\right\|_\alpha
        \Big]\,M_\alpha(x,v).
\]
This yields
\[
X_\alpha
\le
(4C_{\alpha\alpha}\delta_\alpha+2C_{\alpha\beta}\delta_\beta)X_\alpha
+
2C_{\alpha\beta}\delta_\alpha X_\beta.
\]
Summing the two inequalities for \(\alpha=A,B\), we obtain
\[
X_A+X_B
\le
4C_{\mathrm{sum}}(\delta_A+\delta_B)(X_A+X_B).
\]
Since the smallness condition in Theorem~\ref{thm:existence} implies
\[
4C_{\mathrm{sum}}(\delta_A+\delta_B)<1,
\]
we have $X_A+X_B=0.$ Hence, we have
\[
u_A^\#=l_A^\#,\qquad u_B^\#=l_B^\#.
\]
Now, we show that the common limit is a mild solution.
Set
\[
F_\alpha^\#:=u_\alpha^\#=l_\alpha^\#,
\qquad \alpha\in\{A,B\}.
\]
From Proposition~\ref{Existence, uniqueness, monotonicity, and convergence of the iteration}, the sequences \(l_\gamma^{k,\#},u_\gamma^{k,\#}\) satisfy
\[
0\le l_\gamma^{k,\#},u_\gamma^{k,\#}\le \delta_\gamma M_\gamma,
\qquad \gamma\in\{A,B\}, \quad \mbox{uniformly in \(k\).}
\]
Passing to the limit \(k\to\infty\) in the lower iteration formula, one has
\begin{align*}
\begin{aligned}
l_\alpha^{(k+1),\#}(t,x,v)
& =
F_{\alpha0}(x,v)
+\int_0^t
\Bigl[ Q_+^{\alpha\alpha\#}(l_\alpha^k,l_\alpha^k)
+Q_+^{\alpha\beta\#}(l_\alpha^k,l_\beta^k)\\
&-l_\alpha^{(k+1),\#}
\bigl(
R^{\alpha\alpha\#}(u_\alpha^k)
+
R^{\alpha\beta\#}(u_\beta^k)
\bigr)
\Bigr](\tau,x,v)\,d\tau,
\end{aligned}
\end{align*}
and using the dominated convergence theorem, we obtain
\begin{align*}
\begin{aligned}
F_\alpha^\#(t,x,v)
&=
F_{\alpha0}(x,v) \\
&+\int_0^t
\Bigl[ Q_+^{\alpha\alpha\#}(F_\alpha,F_\alpha)
+Q_+^{\alpha\beta\#}(F_\alpha,F_\beta) -F_\alpha^\#
\bigl(
R^{\alpha\alpha\#}(F_\alpha)
+
R^{\alpha\beta\#}(F_\beta)
\bigr)
\Bigr](\tau,x,v)\,d\tau.
\end{aligned}
\end{align*}
This is precisely the mild formulation of the system.
The nonnegativity follows from
\[
F_\alpha^\#=u_\alpha^\#=l_\alpha^\#\ge0.
\]
This yields the desired estimate.
\end{proof}

Hence it suffices to find suitable functions $u_A^{0\#},l_A^{0\#},u_B^{0\#},l_B^{0\#}$ satisfying the beginning condition globally to close the Kaniel-Shinbrot argument. For this, we set
\[
l_A^{0\#} = 0, \quad u_A^{0\#} = \delta_A e^{-m_A\,(p|x|^2+q|v|^2)}, \quad l_B^{0\#} = 0, \quad
u_B^{0\#} = \delta_B e^{-m_B\,(p|x|^2+q|v|^2)}.
\]
Then it follows from \eqref{solution of a linear system} that
\begin{align*}
    l_\alpha^{1\#} = F_{\alpha0}e^{-\int_{0}^{t}\Bigl(R^{\alpha\alpha\#}\!\big(u_\alpha^{0}\big)+R^{\alpha\beta\#}\!\big(u_\beta^{0}\big)\Bigr)\,d\tau}
\end{align*}
and it is obvious to see that
\begin{align*}
    l_\alpha^{1\#}\ge l_\alpha^{0\#}=0
\end{align*}
Similarly, $u_\alpha^{1\#}$ can be constructed and
\begin{align*}
    u_\alpha^{1\#} = F_{\alpha0}+\int_{0}^{t}\left [ Q^{\alpha \alpha \#}_+(u_\alpha^{0},u_\alpha^{0})+Q^{\alpha \beta \#}_+(u_\alpha^{0},u_\beta^{0}) \right ] d\tau
\end{align*}
This shows that 
\[ u_\alpha^{1\#}\ge l_\alpha^{1\#} \]
and, it follows from Lemma~\ref{bounds on the collision operator} that 
\[
    u_\alpha^{1\#} = F_{\alpha0}+\int_{0}^{t}\left [ Q^{\alpha \alpha \#}_+(u_\alpha^{0},u_\alpha^{0})+Q^{\alpha \beta \#}_+(u_\alpha^{0},u_\beta^{0}) \right ] d\tau \le \Big (\frac{\delta _\alpha}{2}+C_{\alpha \alpha }\delta _\alpha\delta _\alpha+C_{\alpha \beta }\delta _\alpha\delta _\beta \Big )M_\alpha (x,v).
\]
Since $\delta _A$ and $\delta _B$ satisfy \eqref{pf:smallness}, we have
\begin{align*}
    u_\alpha^{1\#}\le\delta _\alpha e^{-m_\alpha(p\left | x \right |^2+q\left | v \right | ^2 )}=u_\alpha^{0\#}.
\end{align*}
Hence we have shown that the beginning condition holds.
\subsubsection{Proof of Theorem \ref{thm:positivity}}  \label{sec:4.2.2}
In this part, we provide a proof of Theorem \ref{thm:positivity}.
Fix any \(T>0\). Then, it follows from Proposition~\ref{prop:positivity of mild solution} that there exists a nonnegative mild solution $(\widetilde F_A,\widetilde F_B)$
to \eqref{UUequ} on \([0,T]\), such that
\[
0\le \widetilde F_\alpha^\#(t,x,v)\le \delta_\alpha M_\alpha(x,v),
\quad \alpha\in\{A,B\},~~\mbox{for all \((t,x,v)\in [0,T]\times \mathbb R^6\).}
\]
On the other hand, by Theorem~\ref{thm:existence}, there exists a unique classical solution $(F_A,F_B)$ to \eqref{UUequ} satisfying
\[
|||F_\alpha^\#|||_\alpha\le \delta_\alpha,
\quad \alpha\in\{A,B\}.
\]
In particular,
\[
\|F_\alpha^\#\|_\alpha\le \delta_\alpha,
\quad \alpha\in\{A,B\}.
\]
Since every classical solution satisfies the integral formulation along characteristics,
\((F_A,F_B)\) is also a mild solution on \([0,T]\):
\[
F_\alpha^\#(t,x,v)
=
F_{\alpha0}(x,v)
+
\int_0^t
\Bigl[
Q^{\alpha\alpha\#}(F_\alpha,F_\alpha)
+
Q^{\alpha\beta\#}(F_\alpha,F_\beta)
\Bigr](\tau,x,v)\,d\tau,
\qquad \beta\neq \alpha.
\]
Now, we compare the two mild solutions
\[
(F_A,F_B)
\qquad\text{and}\qquad
(\widetilde F_A,\widetilde F_B).
\]
For \(\alpha\in\{A,B\}\), let \(\beta\in\{A,B\}\setminus\{\alpha\}\). Then, we define
\[
X_\alpha:=\|F_\alpha^\#-\widetilde F_\alpha^\#\|_\alpha.
\]
Repeating the same estimate as in the proof of Proposition~\ref{prop:positivity of mild solution}, with $u_\alpha^\#,\ l_\alpha^\#$
replaced by $
F_\alpha^\#,\ \widetilde F_\alpha^\#,$ 
and using
\[
\|F_\gamma^\#\|_\gamma\le \delta_\gamma,
\quad
\|\widetilde F_\gamma^\#\|_\gamma\le \delta_\gamma,
\quad \gamma\in\{A,B\},
\]
we obtain
\[
X_\alpha
\le
(4C_{\alpha\alpha}\delta_\alpha+2C_{\alpha\beta}\delta_\beta)X_\alpha
+
2C_{\alpha\beta}\delta_\alpha X_\beta.
\]
Summing the two inequalities for \(\alpha=A,B\), we obtain
\[
X_A+X_B
\le
4C_{\mathrm{sum}}(\delta_A+\delta_B)(X_A+X_B).
\]
By the smallness condition chosen in Theorem~\ref{thm:existence}, one has
\[
4C_{\mathrm{sum}}(\delta_A+\delta_B)<1.
\]
Therefore, we have
\[
X_A+X_B=0.
\]
This implies
\[
F_A^\#=\widetilde F_A^\#,\qquad F_B^\#=\widetilde F_B^\#,
\qquad \text{on } [0,T]\times \mathbb R^6.
\]
Since \((\widetilde F_A,\widetilde F_B)\) is nonnegative, it follows that
\[
F_A^\#(t,x,v)\ge 0,\qquad F_B^\#(t,x,v)\ge 0,
\quad (t,x,v)\in [0,T]\times \mathbb R^6.
\]
Because \(T>0\) is arbitrary, we conclude the desired estimate:
\[
F_A^\#(t,x,v)\ge 0,\qquad F_B^\#(t,x,v)\ge 0,
\qquad t\ge 0.
\]
This completes the proof.

\section{Rigorous justification of quasi-elastic limit} \label{sec:Elastic}

In this section, we study the quasi-elastic limit associated with the scaled restitution family
\[
e_\lambda(r):=e(\lambda r), \qquad 0<\lambda\le 1.
\]
Under assumptions $({\mathcal F}_A1)-( {\mathcal F}_A3)$, each scaled law $e_\lambda$ inherits the same structural
properties as the original restitution coefficient $e$, and for every fixed $r\ge 0$ one has
\[
e_\lambda(r)\to 1 \qquad \text{as } \lambda\to 0.
\]
Therefore, it is natural to expect that the inelastic Boltzmann system corresponding to
$e_\lambda$ converges, in the limit $\lambda\to 0$, to the corresponding elastic Boltzmann
system.

The proof follows the same weighted ${\mathcal C}^1$-framework developed in Section~4, but now
all estimates must be uniform with respect to $\lambda$. More precisely, we first derive
$\lambda$-uniform bounds for the gain operator and then repeat the fixed-point argument
uniformly in $\lambda$. This yields global classical solutions in the same ball
$S_{A\delta_A}\times S_{B\delta_B}$ for all $0<\lambda\le 1$. We next establish uniform
$L^\infty$ and first-order derivative bounds, which provide the compactness needed for the
limit procedure. Finally, we pass to the limit in the Duhamel formulation and identify the
limit with the unique solution of the elastic Boltzmann system. We begin with a uniform estimate on the angular part of the gain operator. This is the key
ingredient that allows the constants in the gain estimate to be chosen independently of
$\lambda$. \newline

\subsection{Preparatory estimates} For $\alpha,\beta\in\{A,B\}$, we set
\[
\mu_{\alpha\beta}:=\frac{m_\alpha m_\beta}{m_\alpha+m_\beta}.
\]
For $x>0$, we define
\[
B_{\alpha\beta}^{\lambda}(x)
:=
\frac{1}{x}
\int_{\mathbb S^2}
\frac{|u\cdot\omega|}{e_\lambda(r_\lambda)J_\lambda(r_\lambda)}
\exp\!\Bigl(
-q\mu_{\alpha\beta}\bigl(1-e_\lambda(r_\lambda)^2\bigr)r_\lambda^2
\Bigr)\,d\omega,
\quad |u|=x,
\]
where
\[
r_\lambda=r_\lambda(u,\omega):=\vartheta_\lambda(|u\cdot\omega|).
\]

\begin{lemma} \label{lem:uniform-B-lambda}
There exists a positive constant $B_{\alpha\beta}^*(m_\alpha,m_\beta,q, e(\cdot))$ independent of
$\lambda\in(0,1]$, such that
\[
\sup_{0<\lambda\le1}\sup_{x>0} B_{\alpha\beta}^{\lambda}(x)
\le B_{\alpha\beta}^*<\infty.
\]
\end{lemma}

\begin{proof}
Since the integrand depends only on $x=|u|$ and $|u\cdot\omega|=x|\cos\theta|$, one has
\[
B_{\alpha\beta}^{\lambda}(x)
=
4\pi\int_0^{\pi/2}
\frac{\cos\theta\sin\theta}{e_\lambda(r_\lambda)J_\lambda(r_\lambda)}
\exp\!\Bigl(
-q\mu_{\alpha\beta}\bigl(1-e_\lambda(r_\lambda)^2\bigr)r_\lambda^2
\Bigr)\,d\theta,
\]
where $r_\lambda=\vartheta_\lambda(x\cos\theta)$. \newline

Now, we perform the two one-dimensional changes of variables
\[
\rho=x\cos\theta,
\qquad
\rho=\Psi_\lambda(r)=r e_\lambda(r),
\qquad
d\rho=J_\lambda(r)\,dr
\]
to obtain
\[
B_{\alpha\beta}^{\lambda}(x)
=
\frac{4\pi}{x^2}
\int_0^{\vartheta_\lambda(x)}
r\exp\!\Bigl(
-q\mu_{\alpha\beta}\bigl(1-e_\lambda(r)^2\bigr)r^2
\Bigr)\,dr.
\]
We use 
\[
\Psi_\lambda(r)=r e(\lambda r)=\frac1\lambda \Psi(\lambda r),
\quad
\vartheta_\lambda(x)=\frac1\lambda \vartheta(\lambda x),
\]
and the change of variables $s=\lambda r$ to get
\[
B_{\alpha\beta}^{\lambda}(x)
=
\frac{4\pi}{(\lambda x)^2}
\int_0^{\vartheta(\lambda x)}
s\exp\!\Bigl(
-\frac{q\mu_{\alpha\beta}}{\lambda^2}\bigl(1-e(s)^2\bigr)s^2
\Bigr)\,ds.
\]
We set
\[
y:=\lambda x,
\quad
\Phi(s):=\bigl(1-e(s)^2\bigr)s^2,
\quad
H_\lambda(y):=
\frac1{y^2}\int_0^{\vartheta(y)}
s e^{-q\mu_{\alpha\beta}\Phi(s)/\lambda^2}\,ds.
\]
Then, we have
\[
B_{\alpha\beta}^{\lambda}(x)=4\pi H_\lambda(\lambda x).
\]
Hence it is enough to show that
\[
\sup_{0<\lambda\le1}\sup_{y>0} H_\lambda(y)<\infty.
\]
Since $e$ is non-increasing and not identically equal to $1$, there exist $r_1>0$ and
$\eta_0>0$ such that
\[
\Phi(s)\ge \eta_0 s^2,
\qquad s\ge r_1.
\]
Choose $y_0>0$ sufficiently small so that
\[
e(s)\ge \frac12,
\qquad 0\le s\le 2y_0.
\]
Because
\[
\Psi(2y)=2y e(2y)\ge y
\]
and $\Psi$ is increasing, whenever $0<y\le y_0$. Hence, we have
\[
\vartheta(y)\le 2y,
\qquad 0<y\le y_0.
\]
We now split the estimate into two cases. \newline

\noindent $\bullet$~{\bf Case 1}: Suppose $y\le y_0.$ Then, we have
\[ \vartheta(y)\le 2y,  \quad \mbox{so} \quad 
H_\lambda(y)
\le
\frac1{y^2}\int_0^{2y} s\,ds
=2.
\]
\noindent $\bullet$~{\bf Case 2}: Suppose $y\ge y_0$.  We use $1/y^2\le 1/y_0^2$ and split the integral at $r_1$ to obtain
\[
H_\lambda(y)
\le
\frac1{y_0^2}
\left(
\int_0^{r_1} s\,ds
+
\int_{r_1}^\infty
s\exp\!\left(-\frac{q\mu_{\alpha\beta}\eta_0}{\lambda^2}s^2\right)\,ds
\right).
\]
Since $0<\lambda\le1$,
\[
H_\lambda(y)
\le
\frac1{y_0^2}
\left(
\frac{r_1^2}{2}
+
\frac{1}{2q\mu_{\alpha\beta}\eta_0}
\right)
=:C_1.
\]
We combine the above two cases to find 
\[
\sup_{0<\lambda\le1}\sup_{y>0} H_\lambda(y)
\le \max\{2,C_1\}<\infty.
\]
Therefore, we have the desired estimate:
\[
\sup_{0<\lambda\le1}\sup_{x>0} B_{\alpha\beta}^{\lambda}(x)
=
4\pi
\sup_{0<\lambda\le1}\sup_{y>0} H_\lambda(y)
<\infty.
\]
\end{proof}

As an immediate consequence of the previous lemma, the time-integrated gain operator
satisfies the same type of estimate as in Section~3, but now with constants that are uniform
for all $0<\lambda\le 1$.

\begin{corollary} \label{cor:uniform-lemma-3-4}
For $(f,g)\in S_\alpha\times S_\beta$, any $t\ge0$, and any $(x,v)\in\mathbb R^3\times\mathbb R^3$,
one has
\[
\int_0^t \bigl|Q_+^{\alpha\beta\#,\lambda}(f,g)(\tau,x,v)\bigr|\,d\tau
\le
C_{\alpha\beta}^*
\|f\|_\alpha \|g\|_\beta M_\alpha(x,v),
\]
where
\[
C_{\alpha\beta}^*
:=
\left(\frac{\pi}{m_\beta p}\right)^{1/2}
\left(\frac{\pi}{m_\beta q}\right)^{3/2}
B_{\alpha\beta}^*,
\]
and therefore $C_{\alpha\beta}^*$ is independent of
$\lambda\in(0,1]$.
\end{corollary}

The previous corollary provides precisely the uniform substitute for Lemma~\ref{bounds on the collision operator} that is
needed in the fixed-point argument of Section~4. Hence the global existence theory developed
there can be repeated verbatim, with constants independent of $\lambda$.

\begin{proposition}
Suppose that the conditions \eqref{D-6-0} hold, and let $C_{\alpha\beta}^*$ be the constants
furnished by Corollary~\ref{cor:uniform-lemma-3-4}. Set
\[
C_{\mathrm{sum}}^*:=\sum_{\alpha,\beta\in\{A,B\}}C_{\alpha\beta}^*.
\]
Choose $\delta_A,\delta_B>0$ such that
\[
10C_{\mathrm{sum}}^*(\delta_A+\delta_B)<1.
\]
Then, for every $\lambda\in(0,1]$ the above integral system~\eqref{inelastic integral equation} admits a unique classical
solution:
\[
(F_A^{\#,\lambda},F_B^{\#,\lambda})\in S_{A\delta_A}\times S_{B\delta_B}.
\]
so that the whole family is contained in the same ball
$S_{A\delta_A}\times S_{B\delta_B}$, independently of $\lambda$.
If, in addition, $F_{A0}\ge0$ and $F_{B0}\ge0$, then the solution is nonnegative.
\end{proposition}

\begin{proof}
For each $\lambda\in(0,1]$, we define the fixed-point operator
$T^\lambda=(T_A^\lambda,T_B^\lambda)$ by the right-hand side of the above integral
equations~\eqref{inelastic integral equation}. By Corollary~\ref{cor:uniform-lemma-3-4}, the gain part satisfies the same estimate as in Lemma~\ref{bounds on the collision operator},
with $C_{\alpha\beta}$ replaced by $C_{\alpha\beta}^*$, and these constants are
independent of $\lambda$. The loss part does not involve the restitution coefficient, hence
its bound is also independent of $\lambda$. Repeating verbatim the proofs of Lemma~\ref{bounds for velocity derivatives of the collision operator}- Lemma \ref{lem:T_C1_and_estimates}
and Theorem~\ref{thm:existence}, we obtain, for $\alpha\in\{A,B\}$ and $\beta\neq\alpha$,
\[
\bigl\|T_\alpha^\lambda(F_A^\#,F_B^\#)\bigr\|_\alpha
\le
\frac{\delta_\alpha}{2}
+5C_{\alpha\alpha}^*\delta_\alpha^2
+5C_{\alpha\beta}^*\delta_\alpha\delta_\beta
\]
whenever $(F_A^\#,F_B^\#)\in S_{A\delta_A}\times S_{B\delta_B}$. Therefore
$T^\lambda$ maps $S_{A\delta_A}\times S_{B\delta_B}$ into itself. Moreover, we have
\[
|||T^\lambda(F_{A1}^\#,F_{B1}^\#)-T^\lambda(F_{A2}^\#,F_{B2}^\#)|||
\le
10C_{\mathrm{sum}}^*(\delta_A+\delta_B)\,
|||(F_{A1}^\#-F_{A2}^\#,F_{B1}^\#-F_{B2}^\#)|||.
\]
By the above smallness assumption, $T^\lambda$ is a contraction, uniformly in
$\lambda\in(0,1]$. Hence, by the Banach fixed-point theorem, there exists a unique fixed
point
\[
(F_A^{\#,\lambda},F_B^{\#,\lambda})\in S_{A\delta_A}\times S_{B\delta_B},
\qquad \forall\,\lambda\in(0,1].
\]
Since the first-order derivative estimates are obtained exactly as in Section~4, this fixed
point is a classical solution. The nonnegativity follows from the same comparison argument
as in Theorem~\ref{thm:positivity}.
\end{proof}

\begin{lemma} \label{lem:weighted-maxwellian-estimate}
    For $\beta \in \left \{ A,B \right \}$, we have
    \begin{equation} \label{F-1}
        \int_{\mathbb{R}^3}\left | v-v_* \right | M_\beta (x+t(v-v_*),v_*)dv_* \le \frac{C}{(1+t)^4}(1+\left | x \right |+\left | v \right | ).
    \end{equation}
\end{lemma}
\begin{proof} To estimate the integral \eqref{F-1}, we consider the two cases:
\[  \mbox{Either} \quad 0 \leq t < 1 \quad \mbox{or} \quad t \geq 1. \]

\vspace{0.5cm}

\noindent $\bullet$~\textbf{Case 1} ($0\le t<1$):~In this small time interval, we use 
\[
e^{-m_\beta\bigl[p|x+t(v-v_*)|^{2}+q|v_*|^{2}\bigr]}
\le e^{-m_\beta q|v_*|^{2}},
\]
to obtain
\begin{align*}
\begin{aligned}
&\int_{\mathbb{R}^3} |v-v_*|\,
e^{-m_\beta\left[p|x+t(v-v_*)|^{2}+q|v_*|^{2}\right]}\,dv_* \\
& \hspace{0.5cm} \le \int_{\mathbb{R}^3} (|v|+|v_*|)\,e^{-m_\beta q|v_*|^{2}}\,dv_* = |v|\int_{\mathbb{R}^3} e^{-m_\beta q|v_*|^{2}}\,dv_*
   +\int_{\mathbb{R}^3} |v_*|\,e^{-m_\beta q|v_*|^{2}}\,dv_*\\
& \hspace{0.5cm} = |v|\Bigl(\frac{\pi}{m_\beta q}\Bigr)^{\frac{3}{2}}
   +\frac{2\pi}{(m_\beta q)^2}.
\end{aligned}
\end{align*}
We set 
\[
C_1:=\max\Bigl\{\Bigl(\frac{\pi}{m_\beta q}\Bigr)^{\frac{3}{2}},\ \frac{2\pi}{(m_\beta q)^2}\Bigr\}.
\]
Since $(1+t)^{-4}\ge 2^{-4}$ for $0\le t<1$, we have
\[
\int_{\mathbb{R}^3} |v-v_*|\,
e^{-m_\beta\left[p|x+t(v-v_*)|^{2}+q|v_*|^{2}\right]}\,dv_*
\le \frac{2^{4}C_1}{(1+t)^4}\,\bigl(1+|x|+|v|\bigr).
\]
\vspace{0.2cm}

\noindent $\bullet$ \textbf{Case 2} ($t\ge 1$):~In this case, we use 
\[
e^{-m_\beta\bigl[p|x+t(v-v_*)|^{2}+q|v_*|^{2}\bigr]}
\le e^{-m_\beta p|x+t(v-v_*)|^{2}},
\]
and the change of variables $\bar{\xi}:=x+t(v-v_*)$ (so that $dv_*=t^{-3}d\bar{\xi}$ and
$|v-v_*|=t^{-1}|\bar{\xi}-x|$) to get
\begin{align*}
\begin{aligned}
& \int_{\mathbb{R}^3} |v-v_*|\,
e^{-m_\beta\left[p|x+t(v-v_*)|^{2}+q|v_*|^{2}\right]}\,dv_* \\
& \hspace{1cm} \le \int_{\mathbb{R}^3} \frac{|\bar{\xi}-x|}{t^4}\,e^{-m_\beta p|\bar{\xi}|^{2}}\,d\bar{\xi} \le \frac{1}{t^4}\int_{\mathbb{R}^3}\bigl(|\bar{\xi}|+|x|\bigr)\,e^{-m_\beta p|\bar{\xi}|^{2}}\,d\bar{\xi}\\
& \hspace{1cm} = \frac{1}{t^4}\left(|x|\Bigl(\frac{\pi}{m_\beta p}\Bigr)^{\frac{3}{2}}
+\frac{2\pi}{(m_\beta p)^2}\right).
\end{aligned}
\end{align*}
We set 
\[
C_2:=\max\Bigl\{\Bigl(\frac{\pi}{m_\beta p}\Bigr)^{\frac{3}{2}},\ \frac{2\pi}{(m_\beta p)^2}\Bigr\}.
\]
On the other hand, since $t^{-4}\le 2^{4}(1+t)^{-4}$ for $t\ge 1$, we have
\[
\int_{\mathbb{R}^3} |v-v_*|\,
e^{-m_\beta\left[p|x+t(v-v_*)|^{2}+q|v_*|^{2}\right]}\,dv_*
\le \frac{2^{4}C_2}{(1+t)^4}\,\bigl(1+|x|+|v|\bigr).
\]
Finally, we set $C:=\max\{2^{4}C_1,\ 2^{4}C_2\}$ and combine the two cases to obtain the desired estimate.
\end{proof}
In the next lemma, we combine the auxiliary estimate of Lemma~\ref{lem:weighted-maxwellian-estimate} with the uniform angular bound obtained in
Lemma~\ref{lem:uniform-B-lambda} to derive a pointwise estimate for the collision operator that is uniform
with respect to $\lambda$.
\begin{lemma} \label{lem:uniform-gain-bound}
Suppose that \((F_\alpha^\#,F_\beta^\#)\in S_{\alpha \delta_\alpha}\times S_{\beta \delta_\beta}\).
Then there exists a positive constant $C=C(m_A,m_B,p,q,\delta_A,\delta_B,e)$ independent of \(\lambda\in(0,1]\), such that
\begin{equation} \label{eq:gain-bound}
\hspace{-0.5cm} Q_+^{\alpha\beta\#,\lambda}(F_\alpha,F_\beta)(t,x,v)\le C, \quad \Big | Q^{\alpha\beta\#,\lambda}(F_\alpha,F_\beta)(t,x,v) \Big |
\le C,~~ \forall~(t,x,v)\in \mathbb{R}_+\times\mathbb{R}^6.
\end{equation}
\end{lemma}
\begin{proof} Below, we provide pointwise estimates for $Q_+$ and $Q_-$ separately. \newline

\noindent $\bullet$~Case 1 (Estimate of $Q_+^{\alpha\beta\#,\lambda}(F_\alpha,F_\beta)$):~We set 
\[
u:=v-v_\ast,\qquad v_\ast=v-u.
\]
For fixed \((u,\omega)\), we define the pre-collisional velocities corresponding to
\((v,v_\ast)=(v,v-u)\) by
\[
v_\lambda'
=
v-\frac{m_\beta}{m_\alpha+m_\beta}
\Bigl(1+\frac1{e_\lambda(r_\lambda)}\Bigr)(u\cdot\omega)\omega,
\]
\[
v_{\ast,\lambda}'
=
v-u+\frac{m_\alpha}{m_\alpha+m_\beta}
\Bigl(1+\frac1{e_\lambda(r_\lambda)}\Bigr)(u\cdot\omega)\omega.
\]
Then, we have
\begin{align*}
\begin{aligned}
& Q_+^{\alpha\beta\#,\lambda}(F_\alpha,F_\beta)(t,x,v) \\
& \hspace{0.5cm} =
\int_{\mathbb{R}^3\times S^2}
\frac{|u\cdot\omega|}{e_\lambda(r_\lambda)J_\lambda(r_\lambda)}
F_\alpha^\#\!\bigl(t,x+t(v-v_\lambda'),v_\lambda'\bigr)
F_\beta^\#\!\bigl(t,x+t(v-v_{\ast,\lambda}'),v_{\ast,\lambda}'\bigr)
\,d\omega\,du.
\end{aligned}
\end{align*}
Since \((F_\alpha^\#,F_\beta^\#)\in S_{\alpha \delta_\alpha}\times S_{\beta \delta_\beta}\),
we have
\[
\bigl|F_\alpha^\#(t,X_\lambda',v_\lambda')\bigr|
\le \delta_\alpha M_\alpha(X_\lambda',v_\lambda'),
\qquad
\bigl|F_\beta^\#(t,X_{\ast,\lambda}',v_{\ast,\lambda}')\bigr|
\le \delta_\beta M_\beta(X_{\ast,\lambda}',v_{\ast,\lambda}'),
\]
where
\[
X_\lambda':=x+t(v-v_\lambda'),
\qquad
X_{\ast,\lambda}':=x+t(v-v_{\ast,\lambda}').
\]
Therefore, we have
\[
Q_+^{\alpha\beta\#,\lambda}(F_\alpha,F_\beta)(t,x,v)
\le
\delta_\alpha\delta_\beta
\int_{\mathbb{R}^3\times S^2}
\frac{|u\cdot\omega|}{e_\lambda(r_\lambda)J_\lambda(r_\lambda)}
M_\alpha(X_\lambda',v_\lambda')
M_\beta(X_{\ast,\lambda}',v_{\ast,\lambda}')
\,d\omega\,du.
\]
We use the conservation of momentum together with the inverse-collision dissipation identity to get 
\begin{align*}
\begin{aligned}
& M_\alpha(X_\lambda',v_\lambda')M_\beta(X_{\ast,\lambda}',v_{\ast,\lambda}') \\
& \hspace{0.5cm} \le
M_\alpha(x,v)\,
e^{-m_\beta q|v-u|^2}\,
e^{-m_\beta p|x+t u|^2}\,
\exp\!\Bigl(-q\mu_{\alpha\beta}\bigl(1-e_\lambda(r_\lambda)^2\bigr)r_\lambda^2\Bigr).
\end{aligned}
\end{align*}
Hence, we have
\[
\begin{aligned}
Q_+^{\alpha\beta\#,\lambda}(F_\alpha,F_\beta)(t,x,v)
&\le
\delta_\alpha\delta_\beta\,M_\alpha(x,v)
\int_{\mathbb{R}^3}
e^{-m_\beta q|v-u|^2}e^{-m_\beta p|x+t u|^2}
\\
& \times
\left(
\int_{S^2}
\frac{|u\cdot\omega|}{e_\lambda(r_\lambda)J_\lambda(r_\lambda)}
\exp\!\Bigl(-q \mu_{\alpha\beta}\bigl(1-e_\lambda(r_\lambda)^2\bigr)r_\lambda^2\Bigr)
\,d\omega
\right)\,du .
\end{aligned}
\]
By definition of \(B_{\alpha\beta}^\lambda\) in Lemma~\ref{lem:uniform-B-lambda},
\[
\int_{S^2}
\frac{|u\cdot\omega|}{e_\lambda(r_\lambda)J_\lambda(r_\lambda)}
\exp\!\Bigl(-q \mu_{\alpha\beta}\bigl(1-e_\lambda(r_\lambda)^2\bigr)r_\lambda^2\Bigr)
\,d\omega
=
|u|\,B_{\alpha\beta}^\lambda(|u|).
\]
Therefore, we have
\[
Q_+^{\alpha\beta\#,\lambda}(F_\alpha,F_\beta)(t,x,v)
\le
\delta_\alpha\delta_\beta\,M_\alpha(x,v)
\int_{\mathbb{R}^3}
|u|\,B_{\alpha\beta}^\lambda(|u|)
\,e^{-m_\beta q|v-u|^2}e^{-m_\beta p|x+t u|^2}\,du.
\]
By Lemma~\ref{lem:uniform-B-lambda}, we obtain a uniform bound:
\[
\sup_{0<\lambda\le1}\sup_{r>0}B_{\alpha\beta}^\lambda(r)
\le B_{\alpha\beta}^*<\infty.
\]
Hence, we have
\[
Q_+^{\alpha\beta\#,\lambda}(F_\alpha,F_\beta)(t,x,v)
\le
\delta_\alpha\delta_\beta\,B_{\alpha\beta}^*\,M_\alpha(x,v)\,\int_{\mathbb{R}^3}
|u|\,e^{-m_\beta q|v-u|^2}e^{-m_\beta p|x+t u|^2}\,du.
\]
By Lemma~\ref{lem:weighted-maxwellian-estimate}, we have
\[
Q_+^{\alpha\beta\#,\lambda}(F_\alpha,F_\beta)(t,x,v)
\le
\delta_\alpha\delta_\beta\,B_{\alpha\beta}^*C
\frac{1+|x|+|v|}{(1+t)^4}\,M_\alpha(x,v).
\]
Since
\[
\sup_{(t,x,v)\in\mathbb{R}_+\times\mathbb{R}^6} \Big(
\frac{1+|x|+|v|}{(1+t)^4}\,M_\alpha(x,v) \Big) <\infty,
\]
there exists a constant \(C>0\), independent of \(\lambda\in(0,1]\), such that
\[
Q_+^{\alpha\beta\#,\lambda}(F_\alpha,F_\beta)(t,x,v)\le C,
\]
which verifies \eqref{eq:gain-bound}. \newline

\noindent $\bullet$~Case 2 (Estimate of $Q_-^{\alpha\beta\#,\lambda}(F_\alpha,F_\beta)$):~Recall that 
\[
Q_-^{\alpha\beta\#,\lambda}(F_\alpha,F_\beta)(t,x,v)
=
F_\alpha^\#(t,x,v)
\int_{\mathbb{R}^3\times S^2}
|u\cdot\omega|\,F_\beta^\#(t,x+t u,v-u)\,d\omega\,du.
\]
Again, we use the bounds defining \(S_{\alpha \delta_\alpha}\) and \(S_{\beta \delta_\beta}\) to get
\[
Q_-^{\alpha\beta\#,\lambda}(F_\alpha,F_\beta)(t,x,v)
\le
4\pi\delta_\alpha\delta_\beta\,M_\alpha(x,v)
\int_{\mathbb{R}^3}|u|\,e^{-m_\beta q|v-u|^2}e^{-m_\beta p|x+t u|^2}\,du
\le C,
\]
with \(C\) independent of \(\lambda\).
Therefore, we have the desired estimate  \eqref{eq:gain-bound}:
\[
\bigl|Q^{\alpha\beta\#,\lambda}(F_\alpha,F_\beta)(t,x,v)\bigr|
\le
Q_+^{\alpha\beta\#,\lambda}(F_\alpha,F_\beta)(t,x,v)
+
Q_-^{\alpha\beta\#,\lambda}(F_\alpha,F_\beta)(t,x,v)
\le C.
\]
\end{proof}
In the previous lemma, we derive a uniform bound on the collision operator itself. Since the time
derivative along characteristics is expressed through the collision operator, this immediately
leads to $\lambda$-independent $L^\infty$ and first-order derivative bounds for the family
of solutions.
\begin{lemma} \label{lem:uniform_C1_bound}
Let $(F_A^{\#,\lambda},F_B^{\#,\lambda})$ 
be the unique nonnegative solution to system~\eqref{inelastic integral equation} in $S_{A \delta_A}\times S_{B \delta_B}.$ Then, there exists a constant $C=C(m_A,m_B,p,q,e)>0,$
independent of \(\lambda\in(0,1]\), such that
\begin{equation}\label{eq:uniform-Linfty-bound}
\bigl\|(F_A^{\#,\lambda},F_B^{\#,\lambda})\bigr\|_
{L^\infty(\mathbb{R}_+\times\mathbb{R}^6;\mathbb{R}^2)}
\le C,
\tag{5.2}
\end{equation}
and
\begin{equation}\label{eq:uniform-W1infty-bound}
\bigl\|\partial_t(F_A^{\#,\lambda},F_B^{\#,\lambda})\bigr\|_{L^\infty}
+
\bigl\|\nabla_x(F_A^{\#,\lambda},F_B^{\#,\lambda})\bigr\|_{L^\infty}
+
\bigl\|\nabla_v(F_A^{\#,\lambda},F_B^{\#,\lambda})\bigr\|_{L^\infty}
\le C.
\tag{5.3}
\end{equation}
\end{lemma}
\begin{proof}
In the sequel, we derive the estimates \eqref{eq:uniform-Linfty-bound} and \eqref{eq:uniform-W1infty-bound} one by one. \newline

\noindent $\bullet$~Case A (Derivation of  \eqref{eq:uniform-Linfty-bound}):~For every \(\lambda\in(0,1]\) and
every \(\alpha\in\{A,B\}\),
\begin{equation}\label{eq:Fa-sharp-lambda}
F_\alpha^{\#,\lambda}\in
C^1(\mathbb{R}_+\times\mathbb{R}^3\times\mathbb{R}^3),
\quad
|||F_\alpha^{\#,\lambda}|||_\alpha\le \delta_\alpha.
\tag{5.4}
\end{equation}
Recall that
\[
M_\alpha(x,v)=e^{-m_\alpha(p|x|^2+q|v|^2)}\le 1
\quad \forall~(x,v)\in\mathbb{R}^6.
\]
Hence, it follows from \eqref{eq:Fa-sharp-lambda} that 
\[
|F_\alpha^{\#,\lambda}(t,x,v)|
\le
\|F_\alpha^{\#,\lambda}\|_\alpha\,M_\alpha(x,v)
\le \delta_\alpha.
\]
Similarly, one has 
\[
|\nabla_xF_\alpha^{\#,\lambda}(t,x,v)|
\le
\|\nabla_xF_\alpha^{\#,\lambda}\|_\alpha\,M_\alpha(x,v)
\le \delta_\alpha,
\]
\[
|\nabla_vF_\alpha^{\#,\lambda}(t,x,v)|
\le
\|\nabla_vF_\alpha^{\#,\lambda}\|_\alpha\,M_\alpha(x,v)
\le \delta_\alpha.
\]
Therefore, the estimate \eqref{eq:uniform-Linfty-bound} holds, and the \(x\)- and \(v\)-derivative parts of \eqref{eq:uniform-W1infty-bound}
also follow. 

\vspace{0.2cm}

\noindent $\bullet$~Case B (Derivation of  \eqref{eq:uniform-W1infty-bound}):~Since \((F_A^{\#,\lambda},F_B^{\#,\lambda})\) is a classical solution, along characteristics
it satisfies
\begin{equation}\label{eq:time-derivative-Fsharp-lambda}
\partial_tF_\alpha^{\#,\lambda}(t,x,v)
=
Q^{\alpha\alpha\#,\lambda}(F_\alpha^\lambda,F_\alpha^\lambda)(t,x,v)
+
Q^{\alpha\beta\#,\lambda}(F_\alpha^\lambda,F_\beta^\lambda)(t,x,v),
\qquad \beta\neq\alpha.
\tag{5.5}
\end{equation}
By Lemma~\ref{lem:uniform-gain-bound}, there exists a constant \(C>0\), independent of \(\lambda\in(0,1]\),
such that
\[
\bigl|Q^{\alpha\alpha\#,\lambda}(F_\alpha^\lambda,F_\alpha^\lambda)(t,x,v)\bigr|
+
\bigl|Q^{\alpha\beta\#,\lambda}(F_\alpha^\lambda,F_\beta^\lambda)(t,x,v)\bigr|
\le C
\]
for all $((t,x,v)\in\mathbb{R}_+\times\mathbb{R}^6$. Thus, by \eqref{eq:time-derivative-Fsharp-lambda}, one has 
\[
|\partial_tF_\alpha^{\#,\lambda}(t,x,v)|\le C,
\qquad \alpha\in\{A,B\},
\]
uniformly in \(\lambda\in(0,1]\). Finally, we combine the above bounds and enlarge the constant if necessary, to conclude that
there exists a positive constant $C=C(m_A,m_B,p,q,e)$, independent of \(\lambda\in(0,1]\), such that both \eqref{eq:uniform-Linfty-bound} and \eqref{eq:uniform-W1infty-bound} hold.
\end{proof}

We are now in a position to prove Theorem~\ref{thm:elastic-limit}. The argument consists of three main steps.
First, the uniform bounds obtained above imply local compactness of the family
$\{(F_A^{\#,\lambda},F_B^{\#,\lambda})\}_{0<\lambda\le 1}$. Second, we pass to the limit
separately in the loss and gain terms of the Duhamel formulation. Finally, we identify the
limit with the unique solution of the elastic integral system, which completes the proof of
the quasi-elastic limit.

\subsection{Proof of Theorem~\ref{thm:elastic-limit}} \label{sec:5.2}
Let $\{\lambda_n\}_{n\ge1}\subset(0,1]$ be any sequence such that
\[
\lambda_n\to0 \qquad\text{as }n\to\infty.
\]
For $\alpha\in\{A,B\}$, we set
\[
F_\alpha^{(n)}:=F_\alpha^{\#,\lambda_n},
\quad
F^{(n)}:=(F_A^{(n)},F_B^{(n)}).
\]
Below, we split its proof into several steps. \newline

\noindent $\bullet$~{\bf Step A} (Compactness):~For each $m\in\mathbb N$, we define
\[
B_m:=\{y\in\mathbb R^3:\ |y|<m\},
\qquad
K_m := [0,m]\times \overline{B_m}\times \overline{B_m}.
\]
By Lemma~\ref{lem:uniform_C1_bound}, there exists a constant $C>0$, independent of $n$, such that
\[
\|F^{(n)}\|_{L^\infty(\mathbb R_+\times\mathbb R^3\times\mathbb R^3;\,\mathbb R^2)}
+
\|\nabla_{t,x,v}F^{(n)}\|_{L^\infty(\mathbb R_+\times\mathbb R^3\times\mathbb R^3)}
\le C.
\]
Hence $\{F^{(n)}\}_{n\ge1}$ is uniformly bounded and equi-Lipschitz on each $K_m$.
By the Arzel\`a--Ascoli theorem and a diagonal argument, there exist a subsequence,
still denoted by $\{\lambda_n\}$, and a function
\[
(F_A^\#,F_B^\#)\in C_{\mathrm{loc}}\bigl([0,\infty)\times\mathbb R^6;\mathbb R^2\bigr)
\]
such that
\[
F^{(n)}\to (F_A^\#,F_B^\#)
\qquad\text{in }C(K_m;\mathbb R^2)
\quad\text{for every }m\in\mathbb N.
\]
In particular, we have
\[
F_A^{(n)}\to F_A^\#,\qquad F_B^{(n)}\to F_B^\#
\]
locally uniformly on $[0,\infty)\times\mathbb R_x^3\times\mathbb R_v^3$. \newline

\noindent $\bullet$~{\bf Step B} (Convergence of $\Psi_\lambda$):~For every $R>0$,
\[
\sup_{0\le r\le R}|\Psi_\lambda(r)-r|
=
\sup_{0\le r\le R} r\,|e(\lambda r)-1|
\le
R\sup_{0\le s\le \lambda R}|e(s)-1|
\longrightarrow0
\qquad (\lambda\to0).
\]
Thus, we have
\[
\Psi_\lambda\to \mathrm{Id}
\qquad\text{in }C_{\mathrm{loc}}([0,\infty)).
\]
\vspace{0.2cm}
\noindent $\bullet$~
{\bf Step C} (Passage to the limit in the loss term):~For $\alpha,\beta\in\{A,B\}$, the loss operator does not depend on the restitution law, so we have
\[
Q_-^{\alpha\beta\#,\lambda_n}(F_\alpha^{\lambda_n},F_\beta^{\lambda_n})
=
Q_-^{\alpha\beta\#,(1)}(F_\alpha^{\lambda_n},F_\beta^{\lambda_n}).
\]
Fix $(t,x,v)\in[0,\infty)\times\mathbb R^3\times\mathbb R^3$. For $s\in[0,t]$,
\[
Q_-^{\alpha\beta\#,\lambda_n}(F_\alpha^{\lambda_n},F_\beta^{\lambda_n})(s,x,v)
=
F_\alpha^{(n)}(s,x,v)
\int_{\mathbb R^3\times S^2}
|u\cdot\omega|\,
F_\beta^{(n)}(s,x+su,v-u)\,d\omega\,du.
\]
Since
\[
0\le F_\gamma^{(n)}(s,X,V)\le \delta_\gamma M_\gamma(X,V),
\qquad \gamma\in\{A,B\},
\]
we obtain
\[
\bigl|Q_-^{\alpha\beta\#,\lambda_n}(F_\alpha^{\lambda_n},F_\beta^{\lambda_n})(s,x,v)\bigr|
\le
4\pi\delta_\alpha\delta_\beta
\int_{\mathbb R^3}|u|\,M_\beta(x+su,v-u)\,du.
\]
By Lemma~\ref{lem:weighted-maxwellian-estimate}, the right-hand side belongs to $L^1(0,t)$.
Moreover, by the local uniform convergence of $F_\alpha^{(n)}$ and $F_\beta^{(n)}$,
the integrand converges pointwise for every fixed $(s,u,\omega)$.
Therefore, the dominated convergence theorem yields
\[
\int_0^t
Q_-^{\alpha\beta\#,\lambda_n}(F_\alpha^{\lambda_n},F_\beta^{\lambda_n})(s,x,v)\,ds
\longrightarrow
\int_0^t
Q_-^{\alpha\beta\#,(1)}(F_\alpha,F_\beta)(s,x,v)\,ds.
\]
\vspace{0.2cm}

\noindent $\bullet$ {\bf Step D} (Passage to the limit in the gain term):~We set 
\[
\eta_{\alpha\beta}:=\frac{m_\alpha}{m_\alpha+m_\beta},
\qquad
\eta_{\beta\alpha}:=\frac{m_\beta}{m_\alpha+m_\beta}.
\]
Fix $\alpha,\beta\in\{A,B\}$ and $(s,x,v)\in[0,t]\times\mathbb R^3\times\mathbb R^3$. We also write
\[
u=v-v_*=z+r\omega,
\qquad
z\in\omega^\perp:=\{y\in\mathbb R^3:\ y\cdot\omega=0\},
\qquad r>0,
\]
where the part $r<0$ has been absorbed by the symmetry $\omega\mapsto-\omega$.
In these coordinates, $du=dr\,dz$ and $|u\cdot\omega|=r$. \newline

\noindent Now, we perform the change of variables:
\[
r=\Psi_{\lambda_n}(\rho)=\rho e_{\lambda_n}(\rho),
\qquad
\rho=\vartheta_{\lambda_n}(r),
\qquad
dr=J_{\lambda_n}(\rho)\,d\rho.
\]
Since
\[
\left(1+\frac1{e_{\lambda_n}(\rho)}\right)\Psi_{\lambda_n}(\rho)
=
\left(1+\frac1{e_{\lambda_n}(\rho)}\right)\rho e_{\lambda_n}(\rho)
=
\Psi_{\lambda_n}(\rho)+\rho,
\]
the pre-collisional velocities associated with restitution law $e_{\lambda_n}$ can be written as
\[
V_{\alpha,n}
:=
v-\eta_{\beta\alpha}\bigl(\Psi_{\lambda_n}(\rho)+\rho\bigr)\omega, \quad 
V_{\beta,n}
:=
v-z-\Psi_{\lambda_n}(\rho)\omega
+\eta_{\alpha\beta}\bigl(\Psi_{\lambda_n}(\rho)+\rho\bigr)\omega.
\]
Accordingly, the spatial arguments along characteristics become
\[
X_{\alpha,n}
:=
x+s\eta_{\beta\alpha}\bigl(\Psi_{\lambda_n}(\rho)+\rho\bigr)\omega, \quad 
X_{\beta,n}
:=
x+s\Bigl(
z+\Psi_{\lambda_n}(\rho)\omega
-\eta_{\alpha\beta}\bigl(\Psi_{\lambda_n}(\rho)+\rho\bigr)\omega
\Bigr).
\] 
Therefore, by the definition of the gain operator, one has 
\begin{align*}
\begin{aligned}
& Q_+^{\alpha\beta\#,\lambda_n}(F_\alpha^{\lambda_n},F_\beta^{\lambda_n})(s,x,v) \\
& \hspace{1cm} =
\int_{S^2}\int_{\omega^\perp}\int_0^\infty
\frac{r}{e_{\lambda_n}(\rho)J_{\lambda_n}(\rho)}
F_\alpha^{(n)}(s,X_{\alpha,n},V_{\alpha,n})
F_\beta^{(n)}(s,X_{\beta,n},V_{\beta,n})
\,dr\,dz\,d\omega.
\end{aligned}
\end{align*}
Now the key cancellation occurs:
\[
\frac{r}{e_{\lambda_n}(\rho)J_{\lambda_n}(\rho)}\,dr
=
\frac{\Psi_{\lambda_n}(\rho)}{e_{\lambda_n}(\rho)J_{\lambda_n}(\rho)}
J_{\lambda_n}(\rho)\,d\rho
=
\frac{\rho e_{\lambda_n}(\rho)}{e_{\lambda_n}(\rho)}\,d\rho
=
\rho\,d\rho.
\]
Hence, we have
\[
Q_+^{\alpha\beta\#,\lambda_n}(F_\alpha^{\lambda_n},F_\beta^{\lambda_n})(s,x,v)
=
\int_{S^2}\int_{\omega^\perp}\int_0^\infty
\rho\,\mathcal I_{\alpha\beta,n}(s,x,v,z,\rho,\omega)\,d\rho\,dz\,d\omega,
\]
where
\[
\mathcal I_{\alpha\beta,n}(s,x,v,z,\rho,\omega)
:=
F_\alpha^{(n)}(s,X_{\alpha,n},V_{\alpha,n})
F_\beta^{(n)}(s,X_{\beta,n},V_{\beta,n}).
\]
We also set 
\begin{align*}
\begin{aligned}
& V_{\alpha,1}:=v-2\eta_{\beta\alpha}\rho\,\omega, \quad
V_{\beta,1}:=v-z-\rho\omega+2\eta_{\alpha\beta}\rho\,\omega, \\
& X_{\alpha,1}:=x+2s\eta_{\beta\alpha}\rho\,\omega,
\quad
X_{\beta,1}:=x+s\bigl(z+\rho\omega-2\eta_{\alpha\beta}\rho\,\omega\bigr).
\end{aligned}
\end{align*}
Since $\Psi_{\lambda_n}\to\mathrm{Id}$ locally uniformly, for every fixed
$(s,x,v,z,\rho,\omega)$ one has
\[
V_{\alpha,n}\to V_{\alpha,1},
\quad
V_{\beta,n}\to V_{\beta,1},
\quad
X_{\alpha,n}\to X_{\alpha,1},
\quad
X_{\beta,n}\to X_{\beta,1}.
\]
By the local uniform convergence of $F_\alpha^{(n)}$ and $F_\beta^{(n)}$, we have
\[
\mathcal I_{\alpha\beta,n}(s,x,v,z,\rho,\omega)
\longrightarrow
\mathcal I_{\alpha\beta,1}(s,x,v,z,\rho,\omega),
\]
where
\[
\mathcal I_{\alpha\beta,1}(s,x,v,z,\rho,\omega)
:=
F_\alpha^\#(s,X_{\alpha,1},V_{\alpha,1})
F_\beta^\#(s,X_{\beta,1},V_{\beta,1}).
\]
This is precisely the elastic gain integrand written in the
$(z,\rho,\omega)$-representation. \newline

Next we verify a $\lambda_n$-independent integrable domination. We fix a compact set $K\subset [0,T]\times\mathbb R^3\times\mathbb R^3.$
Since $(F_\alpha^{(n)},F_\beta^{(n)})\in S_{\alpha \delta_\alpha}\times S_{\beta \delta_\beta}$,
\[
0\le F_\gamma^{(n)}(s,X,V)\le \delta_\gamma M_\gamma(X,V)\le \delta_\gamma e^{-m_\gamma q|V|^2},
\qquad \gamma\in\{A,B\}.
\]
Therefore,
\[
|\mathcal I_{\alpha\beta,n}(s,x,v,z,\rho,\omega)|
\le
\delta_\alpha\delta_\beta
e^{-m_\alpha q|V_{\alpha,n}|^2}
e^{-m_\beta q|V_{\beta,n}|^2}.
\]
Since $(s,x,v)\in K$, there exists $R_K>0$ such that $|v|\le R_K$ on $K$.
Because $\Psi_{\lambda_n}(\rho)\ge0$,
\[
|V_{\alpha,n}|
=
\bigl|v-\eta_{\beta\alpha}\bigl(\Psi_{\lambda_n}(\rho)+\rho\bigr)\omega\bigr|
\ge
\eta_{\beta\alpha}\rho-|v|
\ge
\eta_{\beta\alpha}\rho-R_K,
\]
hence
\[
|V_{\alpha,n}|^2
\ge
\frac12\eta_{\beta\alpha}^2\rho^2-R_K^2.
\]
Also, if
\[
v_\perp:=v-(v\cdot\omega)\omega\in\omega^\perp,
\]
then
\[
V_{\beta,n}
=
(v_\perp-z)
+
\Bigl(
v\cdot\omega+\eta_{\alpha\beta}\rho-\eta_{\beta\alpha}\Psi_{\lambda_n}(\rho)
\Bigr)\omega,
\]
so
\[
|V_{\beta,n}|^2\ge |v_\perp-z|^2
\ge \frac12|z|^2-|v_\perp|^2
\ge \frac12|z|^2-R_K^2.
\]
Consequently, there exist constants $C_K,c_K>0$, independent of $n$, such that
\[
\rho\,|\mathcal I_{\alpha\beta,n}(s,x,v,z,\rho,\omega)|
\le
C_K\,\rho\,e^{-c_K(\rho^2+|z|^2)}.
\]
The right-hand side is integrable with respect to $ds\,d\omega\,dz\,d\rho$ on
$[0,T]\times S^2\times\omega^\perp\times(0,\infty)$.
Hence, by the dominated convergence theorem, we have
\[
\int_0^t
Q_+^{\alpha\beta\#,\lambda_n}(F_\alpha^{\lambda_n},F_\beta^{\lambda_n})(s,x,v)\,ds
\longrightarrow
\int_0^t
Q_+^{\alpha\beta\#,(1)}(F_\alpha,F_\beta)(s,x,v)\,ds.
\]
as $n \to \infty$.  \newline

\noindent $\bullet$ {\bf Step E} (Passage to the limit in the Duhamel formula):~For each $n$, the pair $(F_A^{(n)},F_B^{(n)})$ satisfies the integral system \eqref{inelastic integral equation}:
\[
F_A^{(n)}(t,x,v)
=
F_{A0}(x,v)
+
\int_0^t
\Bigl[
Q^{AA\#,\lambda_n}(F_A^{\lambda_n},F_A^{\lambda_n})
+
Q^{AB\#,\lambda_n}(F_A^{\lambda_n},F_B^{\lambda_n})
\Bigr](s,x,v)\,ds,
\]
\[
F_B^{(n)}(t,x,v)
=
F_{B0}(x,v)
+
\int_0^t
\Bigl[
Q^{BB\#,\lambda_n}(F_B^{\lambda_n},F_B^{\lambda_n})
+
Q^{BA\#,\lambda_n}(F_B^{\lambda_n},F_A^{\lambda_n})
\Bigr](s,x,v)\,ds.
\]
Passing to the limit as $n\to\infty$ by Step C and Step D, we obtain
\[
F_A^\#(t,x,v)
=
F_{A0}(x,v)
+
\int_0^t
\Bigl[
Q^{AA\#,(1)}(F_A,F_A)
+
Q^{AB\#,(1)}(F_A,F_B)
\Bigr](s,x,v)\,ds,
\]
\[
F_B^\#(t,x,v)
=
F_{B0}(x,v)
+
\int_0^t
\Bigl[
Q^{BB\#,(1)}(F_B,F_B)
+
Q^{BA\#,(1)}(F_B,F_A)
\Bigr](s,x,v)\,ds.
\]
Thus, the pair $(F_A^\#,F_B^\#)$ solves the elastic integral system \eqref{elastic integral equation}. \newline

Moreover, since each $(F_A^{(n)},F_B^{(n)})$ is nonnegative and satisfies
\[
0\le F_\alpha^{(n)}(t,x,v)\le \delta_\alpha M_\alpha(x,v),
\qquad \alpha\in\{A,B\},
\]
by passing to the limit, one has 
\[
0\le F_\alpha^\#(t,x,v)\le \delta_\alpha M_\alpha(x,v),
\qquad \alpha\in\{A,B\}.
\]
By the uniqueness of the nonnegative solution to system \eqref{elastic integral equation},
we conclude that
\[
(F_A^\#,F_B^\#)=\bigl(F_A^{\#,(1)},F_B^{\#,(1)}\bigr).
\]

Since the original sequence $\{\lambda_n\}_{n\ge1}$ was arbitrary, every sequence
$\lambda_n\to0$ admits a subsequence converging locally uniformly to the same limit
$\bigl(F_A^{\#,(1)},F_B^{\#,(1)}\bigr)$. Therefore the whole family satisfies
\[
(F_A^{\#,\lambda},F_B^{\#,\lambda})
\longrightarrow
\bigl(F_A^{\#,(1)},F_B^{\#,(1)}\bigr)
\]
locally uniformly on $[0,\infty)\times\mathbb R_x^3\times\mathbb R_v^3$ as $\lambda\to0$.
This completes the proof.




\bigskip





\end{document}